\documentclass[11pt,a4paper]{article}
\usepackage{amsmath, amsfonts, amssymb,amsthm}
\usepackage{a4wide}
\usepackage{parskip}
\usepackage{enumitem}
\usepackage{xcolor}
\usepackage{mathrsfs}
\usepackage{cite}
\usepackage{hyperref}

\newcommand{\del}[1]{}

\usepackage{latexsym}

\usepackage[left=1in, right=1in,top=1in,bottom=1in]{geometry}
\allowdisplaybreaks
\newtheorem{theorem}{Theorem}[section]
\newtheorem{proposition}[theorem]{Proposition}
\newtheorem{lemma}[theorem]{Lemma}
\newtheorem{corollary}[theorem]{Corollary}
\theoremstyle{definition}
\newtheorem{definition}[theorem]{Definition}
\newtheorem{remark}[theorem]{Remark}

\numberwithin{equation}{section}
\makeatletter
\renewenvironment{proof}[1][\proofname]{\par\pushQED{\qed}\normalfont
	\topsep6\p@\@plus6\p@\relax
	\trivlist\item[\hskip\labelsep\bfseries#1\@addpunct{.}]\ignorespaces}
	{\popQED\endtrivlist\@endpefalse}
\makeatother
\newcommand{\R}{\mathbb{R}}
\newcommand{\N}{\mathbb{N}}
\newcommand{\Ldel}{\mathcal{L}_\Delta}
\newcommand{\cE}{\mathcal{E}}
\newcommand{\EL}{\mathcal{E}_L}
\newcommand{\HO}{H(\Omega)}

\newcommand{\noi} {\noindent}

\begin{document}
	
\title {
    Normalized Solutions for the Logarithmic Laplacian in Bounded Domains}
\author{ {\bf Archana Prajapati\footnote{e-mail: {\tt matharchana3@gmail.com}}, Asmita Rai\footnote{e-mail: {\tt asmita.rai65@gmail.com}},  \bf  Divya Goel\footnote{e-mail: {\tt divya.mat@iitbhu.ac.in}}} \\ Department of Mathematical Sciences, \\Indian Institute of Technology (BHU),\\ Varanasi, 221005, India}
\date{}
\maketitle
\begin{abstract}
We study normalized solutions of
$$
\Ldel u=\sigma u\ln|u|+\lambda u\ \text{ in }\Omega,\qquad u=0\ \text{ in }\R^N\setminus\Omega,\qquad \int_\Omega u^2\,dx=c,
$$
where $\Omega\subset\R^N$ is a bounded Lipschitz domain, $\Ldel$ is the logarithmic Laplacian and $\sigma>0$. The multiplier $\lambda$ can be removed by multiplying $u$ by a constant. For $0<\sigma<4/N$, a normalized ground state exists for every $c>0$, and its energy is an explicit function of $c$. For $\sigma\ge4/N$, no ground state exists, and for $\sigma=4/N$ we find the exact ground state level. We prove a P\'olya--Szeg\H o inequality for $\Ldel$. It gives a Faber--Krahn inequality and shows that, in a ball, ground states do not change sign. For $0<\sigma<4/N$, we find infinitely many normalized solutions, and their energies and multipliers grow like $\ln k$. Finally, we let $s\to0^+$. Normalized ground states of $(-\Delta)^su=|u|^{\sigma s}u+\Lambda u$ then converge, along subsequences, strongly in the energy space to a normalized ground state of the logarithmic problem. The proof uses an $L^\infty$ bound that does not depend on $s$.

\medskip

\end{abstract}

\section{Introduction}\label{sec:intro}

In this paper we study standing waves with prescribed mass for the logarithmic Schr\"odinger equation with the logarithmic Laplacian,
\begin{equation}\label{eq:z1}
i\,\partial_t\Phi=\Ldel\Phi-\sigma\,\Phi\ln|\Phi|\quad\text{in }\Omega\times\R,\qquad \Phi=0\quad\text{in }(\R^N\setminus\Omega)\times\R .
\end{equation}
Here $N\ge1$, $\Omega\subset\R^N$ is a bounded Lipschitz domain, $\sigma>0$, and $\Ldel$ is the logarithmic Laplacian, that is, the operator with Fourier symbol $2\ln|\xi|$:
\begin{equation}\label{eq:z2}
\widehat{\Ldel u}(\xi)=2\ln|\xi|\,\widehat u(\xi).
\end{equation}
The logarithmic nonlinearity was introduced by Bia{\l}ynicki-Birula and Mycielski \cite{BBM}; the equation $i\partial_t\Phi=-\Delta\Phi-\sigma\Phi\ln|\Phi|$ is studied in \cite{Caz83,dAMS,CD} and the references therein. The operator $\Ldel$ is the derivative of the fractional Laplacian at $s=0$,
\begin{equation}\label{eq:z3}
(-\Delta)^s=I+s\,\Ldel+o(s)\qquad \text{as }s\to0^+,
\end{equation}
see \cite{CW}. So it appears in the limit $s\to0^+$ of fractional models, such as the fractional Schr\"odinger equation \cite{Las}. For more background on $\Ldel$ we refer to \cite{CW,HSS,CV,AGV}. We do not study the Cauchy problem for \eqref{eq:z1}. Formally, the mass $\int_\Omega|\Phi(x,t)|^2\,dx$ does not depend on $t$, and we prescribe it.

A standing wave $\Phi(x,t)=e^{-i\lambda t}u(x)$, with $u$ real and $\lambda\in\R$, solves \eqref{eq:z1} if and only if
\begin{equation}\label{eq:z4}
\Ldel u=\sigma u\ln|u|+\lambda u\ \text{ in }\Omega,\qquad u=0\ \text{ in }\R^N\setminus\Omega .
\end{equation}
There are two ways to study \eqref{eq:z4}. One can fix the frequency $\lambda$; for $\Ldel$ this is done in \cite{HSS,AGV}, and in \cite{CCH} for the related logarithmic Schr\"odinger operator. Or one can fix the mass and treat $\lambda$ as an unknown. We follow the second way. Let $\HO$ be the energy space of Chen and Weth \cite{CW}, recalled in Section~\ref{sec:prelim}. Given $c>0$, we look for pairs $(u,\lambda)\in\HO\times\R$ such that $u$ is a weak solution of \eqref{eq:z4} and
\begin{equation}\label{eq:z5}
\int_\Omega u^2\,dx=c .
\end{equation}
Here $\lambda$ is a Lagrange multiplier: such solutions are the critical points, on the $L^2$-spheres
\begin{equation}\label{eq:z6}
S(c):=\big\{u\in\HO:\ \|u\|_{L^2(\Omega)}^2=c\big\},
\end{equation}
of the energy
\begin{equation}\label{eq:z7}
E(u):=\frac12\,\EL(u,u)-\frac\sigma2\int_\Omega u^2\ln|u|\,dx+\frac\sigma4\int_\Omega u^2\,dx ,
\end{equation}
where $\EL$ is the quadratic form of $\Ldel$ on $\HO$, see \eqref{eq:z13}. The last term is constant on $S(c)$; with it, $E'(u)v=\EL(u,v)-\sigma\int_\Omega u\ln|u|\,v\,dx$. Since $\HO$ embeds into no $L^p(\Omega)$ with $p>2$, the $C^1$ regularity of $E$ is not standard; it is proved in Proposition~\ref{Pz6}. We set
\begin{equation}\label{eq:z8}
m(c):=\inf_{u\in S(c)}E(u).
\end{equation}
\begin{definition}\label{Dz1}
A pair $(u,\lambda)\in S(c)\times\R$ solving \eqref{eq:z4} weakly is a normalized solution of \eqref{eq:z4}--\eqref{eq:z5}. It is a normalized ground state if $E(u)=m(c)$.
\end{definition}

The logarithm gives the problem a special structure. Since $\ln|tu|=\ln t+\ln|u|$, we have $E(tu)=t^2E(u)-\frac\sigma2t^2(\ln t)\|u\|_{L^2}^2$ for $t>0$. Hence $m(c)=c\,m(1)-\frac\sigma4\,c\ln c$ whenever $m(1)>-\infty$ (Proposition~\ref{Pz7}). Moreover, the multiplier can be removed by a change of amplitude: $(u,\lambda)$ solves \eqref{eq:z4} if and only if $v=e^{\lambda/\sigma}u$ solves the fixed-frequency problem
\begin{equation}\label{eq:z9}
\Ldel v=\sigma v\ln|v|\ \text{ in }\Omega,\qquad v=0\ \text{ in }\R^N\setminus\Omega .
\end{equation}
Conversely, every nontrivial solution $v$ of \eqref{eq:z9} gives, for every $c>0$, the normalized solution $\sqrt c\,v/\|v\|_{L^2}$. Let $\ell_\sigma$ be the least-energy level of \eqref{eq:z9}, that is, the infimum of $E$ on the Nehari set of \eqref{eq:z9}. For $0<\sigma<\frac4N$, the normalized ground states at mass $c$ are exactly the functions $\sqrt c\,v/\|v\|_{L^2}$ with $v$ a least-energy solution of \eqref{eq:z9}, and their level and multiplier are given by $\ell_\sigma$, see \eqref{eq:z32}. For the local equation $-\Delta u+\lambda u=\sigma u\ln|u|$ this correspondence is classical \cite{Caz83,dAMS,GS}. So the normalized problem and the fixed-frequency problem are equivalent, and we use this in both directions.

The exponent $\sigma=\frac4N$ is critical for \eqref{eq:z4}. For $(-\Delta)^s$ the Sobolev exponent is $2^*_s=2+\frac{4s}N+O(s^2)$ and the mass-critical exponent is $2+\frac{4s}N$, and both have derivative $\frac4N$ at $s=0$. So $\sigma=\frac4N$ is both the $L^2$-critical and the Sobolev-critical exponent, and no exponent is mass-supercritical and Sobolev-subcritical. The threshold is visible in the logarithmic Sobolev inequality \eqref{eq:z17} of \cite{Bec,HSS}: inserted into \eqref{eq:z7} on $S(c)$, it leaves the quadratic form with the coefficient
\begin{align*}
\theta:=1-\frac{\sigma N}4 ,
\end{align*}
which is positive exactly in the mass-subcritical range $0<\sigma<\frac4N$. The same number explains why we work in a bounded domain. Let $m_{\R^N}(c)$ be the infimum of $E(u)$ over $u\in C_c^\infty(\R^N)$ with $\|u\|_{L^2}^2=c$, where $E(u)$ is computed in any ball containing the support of $u$. Since the dilations $u_\mu(x)=\mu^{N/2}u(\mu x)$ satisfy $E(u_\mu)=E(u)+\theta(\ln\mu)\|u\|_{L^2}^2$ (Lemma~\ref{Lz13}), $m_{\R^N}(c)=-\infty$ for every $\sigma\neq\frac4N$, in agreement with \cite{CZ}. In a bounded domain only the concentration $\mu\to\infty$ is possible, so $\sigma=\frac4N$ is also the threshold in $\Omega$.

Two difficulties are specific to \eqref{eq:z4}--\eqref{eq:z5}. First, compactness fails at the growth of the nonlinearity: $\HO$ embeds continuously, but not compactly, into the Orlicz space $L^\varphi(\Omega)$ with $\varphi(t)=t^2\ln(e+t)$, and into no smaller Orlicz space \cite{AGV}, and $u^2\ln|u|$ has the growth of $\varphi$. As in \cite{HSS,AGV}, we recover compactness from \eqref{eq:z17} and a Brezis--Lieb splitting in the Orlicz modular. Second, no regularity theory that is uniform as $s\to0^+$ is available \cite{FJW}: since $2^*_s\to2$, the gain of integrability in each step of a De Giorgi or Moser iteration tends to zero.

We recall the known results. For the local equation $-\Delta u+\lambda u=\sigma u\ln|u|$, stable standing waves are constructed in \cite{Caz83}, see also \cite{CL,Ard}, and infinitely many solutions are obtained in \cite{dAMS,SS}. Normalized solutions are obtained in \cite{GS} for fractional sublinear equations of logarithmic type in $\R^N$, and in \cite{ZZ} for logarithmic Schr\"odinger systems on bounded domains; for power nonlinearities we refer to \cite{Jean}. For $\Ldel$, Chen and Weth \cite{CW} introduced the space $\HO$, solved the Dirichlet problem and proved a Faber--Krahn inequality for the first eigenvalue, and the embedding $\HO\hookrightarrow L^2(\Omega)$ is compact \cite{JW}. Hern\'andez-Santamar\'ia and Salda\~na \cite{HSS} studied the small-order limit of nonlinear fractional problems (see \cite{AS} for sublinear-type problems), proved the logarithmic Sobolev inequality on $\HO$, and obtained least-energy solutions of \eqref{eq:z9} for $0<\sigma<\frac4N$. Arora, Giacomoni and Vaishnavi \cite{AGV} identified the sharp Orlicz embedding and treated \eqref{eq:z4} with $\lambda u$ replaced by a nonlinearity $f(x,u)$, for instance $f(x,u)=g(x)u$ with $g\in L^\infty(\Omega)$ \cite[Theorem~2.8 and Remark~2.10]{AGV}, together with the small-order limits \cite[Theorems~2.19 and 2.20]{AGV}; for the logarithmic $p$-Laplacian, sharp embeddings and problems with critical growth are studied in \cite{AGHV}.  Bounds for Dirichlet eigenfunctions of $(-\Delta)^s$ that are uniform as $s\to0^+$ are proved in \cite{FJW}, and the eigenvalues of $\Ldel$ are studied in \cite{CVeig,LW}. See also \cite{CZ,AM,Feu,CCH}.

In all these works on $\Ldel$ the frequency is fixed or absent. By the equivalence above, for $0<\sigma<\frac4N$ the existence and the sign of normalized ground states follow from \cite[Theorem~1.2]{HSS}; we add the compactness of every minimizing sequence (Proposition~\ref{Pz1}). The new results are the following: the case $\sigma\ge\frac4N$, where the ground state level is computed and is not attained (Theorem~\ref{Tz2}); a P\'olya--Szeg\H o inequality for $\EL$, with a Faber--Krahn inequality for the ground state level (Theorem~\ref{Tz1}); infinitely many normalized solutions, with levels and multipliers of order $\ln k$ (Theorem~\ref{Tz3}); and the strong convergence, as $s\to0^+$, of normalized ground states of fractional problems, with $L^\infty$ bounds (Theorems~\ref{Tz4} and \ref{Tz5}).

In the statements below, $\lambda_k^L(\Omega)$, $k\in\N$, are the Dirichlet eigenvalues of $\Ldel$ in $\Omega$, in nondecreasing order and repeated according to multiplicity (Proposition~\ref{Pz2}\textit{(iv)}), and $K(c):=\frac\sigma4\,c\ln c+\big(\frac{\sigma Na_N}8-\frac\sigma4\big)c$, where $a_N$ is the constant in \eqref{eq:z18}. Our first result concerns ground states in the mass-subcritical range. The compactness in part \textit{(ii)} is not stated in \cite[Theorem~1.2]{HSS}; it is the input of the method of Cazenave and Lions \cite{CL}, and we use it in Section~\ref{sec:E}.

\begin{proposition}\label{Pz1}
Let $\Omega\subset\R^N$ be a bounded Lipschitz domain and $0<\sigma<\frac4N$. Then for every $c>0$:
\begin{enumerate}
\item[(i)] $E$ is bounded below and coercive on $S(c)$, so $m(c)\in\R$.
\item[(ii)] every minimizing sequence for $m(c)$ is relatively compact in $\HO$. In particular, $m(c)$ is attained.
\item[(iii)] every minimizer solves \eqref{eq:z4} weakly with the multiplier $\lambda(c)=\frac\sigma2\ln\frac{4\ell_\sigma}{\sigma c}$, where $\ell_\sigma>0$ is the least-energy level of \eqref{eq:z9};
\item[(iv)] every normalized ground state $u$ satisfies either $u\ge0$ a.e.\ in $\Omega$ or $u\le0$ a.e.\ in $\Omega$. Moreover, a nonnegative normalized solution does not vanish a.e.\ on any nonempty open subset of $\Omega$.
\end{enumerate}
\end{proposition}

Chen and Weth note that it is unclear how $\EL$ changes under Schwarz symmetrization \cite[Section~1 and Remark~3.7]{CW}. They obtain the Faber--Krahn inequality for the first eigenvalue \cite[Corollary~1.6]{CW} from the fractional one by the limit $s\to0^+$; the same is done in \cite{DJS} for the logarithmic $p$-Laplacian. Our next result is a P\'olya--Szeg\H o inequality for $\EL$. Part \textit{(i)} was obtained independently by Hajaiej, Li and Zhan \cite[Theorem~1.1]{HLZ}, for the logarithmic $p$-Laplacian in $\R^N$ and by a direct method; they also characterize the cases of equality. Let $u^*$ be the Schwarz symmetrization of $|u|$, let $\Omega^*$ be the open ball centred at the origin with $|\Omega^*|=|\Omega|$, and write $m_\Omega(c)$ and $\lambda_\Omega(c)$ for the level and the multiplier of Proposition~\ref{Pz1} in $\Omega$.

\begin{theorem}\label{Tz1}
Let $\Omega\subset\R^N$ be a bounded Lipschitz domain.
\begin{enumerate}
\item[(i)] For every $u\in\HO$ we have $u^*\in H(\Omega^*)$ and $\EL(u^*,u^*)\le\EL(u,u)$.
\item[(ii)] If $0<\sigma<\frac4N$ and $c>0$, then $m_{\Omega^*}(c)\le m_\Omega(c)$ and $\lambda_{\Omega^*}(c)\le\lambda_\Omega(c)$.
\item[(iii)] If $0<\sigma<\frac4N$, $c>0$ and $\Omega$ is a ball, then every normalized ground state $u$ satisfies either $u>0$ a.e.\ in $\Omega$ or $u<0$ a.e.\ in $\Omega$, and there is a normalized ground state that is radially symmetric and nonincreasing in the distance to the centre of $\Omega$.
\end{enumerate}
\end{theorem}

Part \textit{(ii)} is a Faber--Krahn inequality for the ground state level, and part \textit{(iii)} improves Proposition~\ref{Pz1}\textit{(iv)} in balls. At and above the critical exponent the picture changes.

\begin{theorem}\label{Tz2}
Let $\Omega\subset\R^N$ be a bounded Lipschitz domain and $c>0$.
\begin{enumerate}
\item[(i)] If $\sigma>\frac4N$, then $m(c)=-\infty$. Moreover, $\ell_\sigma=0$, the level $\ell_\sigma$ is not attained, and problem \eqref{eq:z9} has no least-energy solution.
\item[(ii)] If $\sigma=\frac4N$, then
\begin{align*}
m(c)=m_{\R^N}(c)=\frac cN\Big(1-\ln\frac c{c_\sharp}\Big),\qquad c_\sharp:=e^{-Na_N/2}.
\end{align*}
In particular $m(c)$ does not depend on $\Omega$. Moreover, $m(c)$ is not attained, every minimizing sequence $(u_n)\subset S(c)$ for $m(c)$ satisfies $\|u_n\|_{\HO}\to\infty$, $\EL(u_n,u_n)\to\infty$ and $\int_\Omega u_n^2\ln|u_n|\,dx\to\infty$, and problem \eqref{eq:z9} with $\sigma=\frac4N$ has no least-energy solution.
\end{enumerate}
\end{theorem}

The non-attainment is proved as for the best Sobolev constant in a bounded domain \cite[Chapter~III]{Struwe}: the level does not depend on the domain, so a minimizer in $\Omega$ would also be a minimizer in a larger ball, and this is excluded by Lemma~\ref{Lz12}, which replaces the strong maximum principle. In contrast with the Brezis--Nirenberg problem \cite{BN}, the linear term $\lambda u$ cannot restore the existence of a least-energy solution, because it is removed by a change of amplitude (Proposition~\ref{Pz8}\textit{(iv)}). For least-energy solutions and constant weights, this settles the case $\sigma\ge\frac4N$ left open in \cite[Section~6]{AGV}. Theorem~\ref{Tz2} concerns only ground states: we do not know whether \eqref{eq:z4}--\eqref{eq:z5} has solutions above the level $m(c)$ when $\sigma=\frac4N$, or any solution at all when $\sigma>\frac4N$; compare \cite[Remark 7.1]{HSS}.

For $0<\sigma<\frac4N$, the ground state is the first of infinitely many normalized solutions, and the same scaling law holds for all of them.

\begin{theorem}\label{Tz3}
Let $\Omega\subset\R^N$ be a bounded Lipschitz domain, $0<\sigma<\frac4N$ and $c>0$. Then problem \eqref{eq:z4}--\eqref{eq:z5} possesses infinitely many pairs $\pm u$ of normalized solutions. More precisely, the minimax values $c_k(c)$, $k\in\N$, defined in \eqref{eq:z48} through the Krasnoselskii genus are critical values of $E$ on $S(c)$ and satisfy:
\begin{enumerate}
\item[(i)] For every $k\in\mathbb{N}$, $c_k(c)=c\,c_k(1)-\frac{\sigma}{4}c\ln c$.
\item[(ii)] As $k\to\infty$,
$c_k(c)\geq\frac{\theta}{2}\lambda_k^L(\Omega)c-K(c)
\rightarrow+\infty$.
\item[(iii)] every normalized solution at level $c_k(c)$ has the multiplier $\lambda_{(k)}(c)=2c_k(1)-\frac\sigma2(\ln c+1)$, and $\lambda_{(k)}(c)\to+\infty$ as $k\to\infty$.
\end{enumerate}
In particular, there is a sequence of normalized solutions with energies and multipliers tending to $+\infty$, at every mass.
\end{theorem}

By the result of Chen and V\'eron \cite[Corollary 1.4]{CVeig}, which uses the normalization \eqref{eq:z2}, the eigenvalues satisfy $\lambda_k^L(\Omega)/\ln k\to\frac2N$. With Theorem~\ref{Tz3} this gives the growth rate of the levels.

\begin{corollary}\label{Cz1}
Under the assumptions of Theorem~\ref{Tz3},
\begin{align*}
\frac{\theta c}{N}&\le\liminf_{k\to\infty}\frac{c_k(c)}{\ln k}\le\limsup_{k\to\infty}\frac{c_k(c)}{\ln k}\le\frac cN,\\
\frac{2\theta}{N}&\le\liminf_{k\to\infty}\frac{\lambda_{(k)}(c)}{\ln k}\le\limsup_{k\to\infty}\frac{\lambda_{(k)}(c)}{\ln k}\le\frac2N .
\end{align*}
\end{corollary}

Thus the levels and the multipliers are of order $\ln k$, and the bounds on the rate do not depend on $\Omega$. The factor $\theta$ in the lower bounds comes from the use of the logarithmic Sobolev inequality on the whole of $S(c)$; we expect that $c_k(c)/\ln k\to\frac cN$, see Remark~\ref{Rz2}. Through \eqref{eq:z9}, Theorem~\ref{Tz3} also gives infinitely many solutions of the fixed-frequency problem.

\begin{corollary}\label{Cz2}
Let $\Omega\subset\R^N$ be a bounded Lipschitz domain and $0<\sigma<\frac4N$. Then problem \eqref{eq:z9} has a sequence of solutions $v_k$, $k\in\N$, such that
\begin{align*}
E(v_k)=\frac\sigma4\exp\Big(\frac{4c_k(1)-\sigma}\sigma\Big),\qquad
\frac{4\theta}{\sigma N}\le\liminf_{k\to\infty}\frac{\ln E(v_k)}{\ln k}\le\limsup_{k\to\infty}\frac{\ln E(v_k)}{\ln k}\le\frac4{\sigma N}.
\end{align*}
In particular $E(v_k)\to+\infty$, and infinitely many of the $v_k$ are distinct.
\end{corollary}

We did not find a multiplicity result for \eqref{eq:z9} in the literature on $\Ldel$. The closest results concern least-energy solutions \cite{HSS,AGV,CCH}, the Fu\v{c}\'{\i}k spectrum \cite{AM}, and one nontrivial solution for the logarithmic $p$-Laplacian with nonlinearities $g$ such that $g(t)=o(t\ln|t|)$ as $|t|\to\infty$ \cite{AHP}, a class that excludes $\sigma u\ln|u|$. Since $E$ is even on $\HO$, a symmetric mountain pass theorem is another possible route, whose hypotheses we have not checked; the constrained approach gives in addition the energies $E(v_k)$ and their growth rate.

We now turn to the small-order limit. For $0<s<\min\{1,\frac N2\}$, let $H^s_0(\Omega)$ be the closure of $C_c^\infty(\Omega)$ in $H^s(\R^N)$, let $I_s(u):=\int_{\R^N}|\xi|^{2s}|\widehat u(\xi)|^2\,d\xi$ and $p(s):=2+\sigma s$, and let
\begin{equation}\label{eq:z10}
\widetilde E_s(u):=\frac1s\Big(\frac12I_s(u)-\frac1{p(s)}\int_\Omega|u|^{p(s)}\,dx\Big),\qquad \widetilde m_s(c):=\inf\Big\{\widetilde E_s(u):\ u\in H^s_0(\Omega),\ \|u\|_{L^2}^2=c\Big\}.
\end{equation}
Since $p(s)-2=\sigma s<\frac{4s}N$, the fractional Schr\"odinger equation $(-\Delta)^su=|u|^{p(s)-2}u+\Lambda u$ is mass-subcritical. For small $s>0$ the level $\widetilde m_s(c)$ is attained by some $u_s$, which solves this equation with a Lagrange multiplier $\Lambda=\Lambda_s$ (Lemma~\ref{Lz17}).

\begin{theorem}\label{Tz4}
Let $\Omega\subset\R^N$ be a bounded Lipschitz domain, $0<\sigma<\frac4N$ and $c>0$, and for small $s>0$ let $u_s$ and $\Lambda_s$ be as above.
\begin{enumerate}
\item[(i)] As $s\to0^+$, $\widetilde m_s(c)\to m(c)$ and $\Lambda_s/s\to\lambda(c)$. Every sequence $s_n\to0^+$ has a subsequence along which $u_{s_n}\to u_0$ in $L^2(\Omega)$ and weakly in $\HO$, where $u_0$ is a normalized ground state. If $u_s\ge0$ for all $s$, then $u_0\ge0$.
\item[(ii)] There are $s_2>0$ and $K_\infty=K_\infty(N,\sigma,c,\Omega)$ such that $\|u_s\|_{L^\infty(\Omega)}\le K_\infty$ for all $0<s<s_2$.
\item[(iii)] Along the subsequence of \textit{(i)}, $u_{s_n}\to u_0$ strongly in $\HO$, and $\|u_0\|_{L^\infty(\Omega)}\le K_\infty$.
\end{enumerate}
\end{theorem}

For fixed $s$, each $u_s$ is bounded (Lemma~\ref{Lz18}), but the bound depends on $s$. Part \textit{(ii)} adapts the $\delta$-decomposition of \cite{FJW} from the linear eigenvalue problem to our superlinear problem; it needs $\theta>0$ (Remark~\ref{Rz1}), does not use part \textit{(i)}, and is needed only for part \textit{(iii)}. The minimizers $u_s$ may be chosen nonnegative, and then $u_0\ge0$. The whole family converges if the nonnegative normalized ground state is unique; for the fixed-frequency problem, uniqueness is known only for $\sigma<0$ \cite[Theorems~2.13 and 2.15]{AGV}. The same method gives an a priori bound for bounded normalized solutions.

\begin{theorem}\label{Tz5}
Let $\Omega\subset\R^N$ be a bounded Lipschitz domain, $0<\sigma<\frac4N$ and $c>0$. If $(u,\lambda)$ is a normalized solution of \eqref{eq:z4}--\eqref{eq:z5} and $u\in L^\infty(\Omega)$, then
\begin{align*}
\|u\|_{L^\infty(\Omega)}^{\theta}\le\Big(\frac{2c_Nc}N\Big)^{1/2}\exp\Big(\frac N4\big(\lambda-\rho_N+1\big)\Big),
\end{align*}
where $\theta=1-\frac{\sigma N}4$, and $c_N$, $\rho_N$ are the constants in \eqref{eq:z11}.
\end{theorem}

Theorem~\ref{Tz5} applies to the ground states $u_0$ of Theorem~\ref{Tz4}, with $\lambda=\lambda(c)$. By Proposition~\ref{Pz8}\textit{(iii)}, Theorem~\ref{Tz4}\textit{(iii)} therefore gives a bounded nonnegative least-energy solution of \eqref{eq:z9} for every $0<\sigma<\frac4N$. We do not know whether every normalized solution is bounded.

The paper is organized as follows. Section~\ref{sec:prelim} recalls known results and proves the Orlicz estimates and the $C^1$ regularity of $E$. Section~\ref{sec:GS} contains the scaling law, the reduction to \eqref{eq:z9}, and the proofs of Proposition~\ref{Pz1} and Theorems~\ref{Tz1} and \ref{Tz2}. Theorem~\ref{Tz3} and its corollaries are proved in Section~\ref{sec:F}, and Theorems~\ref{Tz4} and \ref{Tz5} in Section~\ref{sec:E}.

\section{Preliminaries}\label{sec:prelim}
\subsection{Functional framework}
Throughout this paper, all functions are assumed to be real-valued and $\Omega$ is the fixed domain. When a statement is applied in another bounded open set $D$, we write $H(D)$, $m_D(c)$ and $\lambda_D(c)$ for the corresponding objects; the quadratic form $\EL$ is the same, since all integrals defining it are taken over $\R^N\times\R^N$. We adopt the unitary Fourier transform as
\[
\widehat{u}(\xi) = (2\pi)^{-N/2} \int_{\mathbb{R}^N} e^{-ix\cdot\xi} u(x)\,dx,
\]
which is an isometry of $L^2$, $\|\widehat{u}\|_{L^2} = \|u\|_{L^2}$, and the translation property $\widehat{u(\cdot+z)}(\xi) = e^{iz\cdot\xi}\widehat{u}(\xi)$ for every $z\in \R^N$. Let $\omega_{N-1} := |\mathbb{S}^{N-1}| = 2\pi^{N/2}/\Gamma(N/2)$ denote the surface measure of the unit sphere in $\R^N$. We define the dimensional constants
\begin{equation}\label{eq:z11}
c_N := \pi^{-N/2}\Gamma\!\left(\frac{N}{2}\right) = \frac{2}{\omega_{N-1}}, \qquad \rho_N := 2\ln 2 + \psi\!\left(\frac{N}{2}\right) - {\gamma_E},
\end{equation}
where $\psi=\Gamma'/\Gamma$ is the digamma function and ${\gamma_E}=-\Gamma'(1)$ is the
Euler--Mascheroni constant. In particular, we note the identity $c_N\,\omega_{N-1}=2$. We set
\begin{align*}
\varphi(t):=t^2\ln(e+t),\qquad
\Psi(t):=\frac{t^2}{\ln(e+t)}\qquad(t\ge0),
\end{align*}
along with the parameter
\begin{align*}
\theta:=1-\frac{\sigma N}{4} .
\end{align*}
For any measurable function $u$, we define the integral functional
\[
\varrho(u):=\int\varphi(|u|)\,dx\qquad\text{and}\qquad {\mathcal K}(u):=\int u^2\ln\big(1+\tfrac{e}{|u|}\big)\,dx.
\]
The operator $\Ldel$ is governed by the kernels
$k(z):=\mathbf 1_{B_1}(z)|z|^{-N}$ and $j(z):=\mathbf 1_{\R^N\setminus B_1}(z)|z|^{-N}$. According to \cite[Theorem 1.1]{CW}, for every $u\in C_c^\beta(\R^N)$ with $\beta>0$, $\Ldel$ admits the representation
\begin{equation}\label{eq:z12}
\Ldel u(x)=c_N\int_{\R^N}\frac{u(x)\mathbf 1_{B_1(x)}(y)-u(y)}{|x-y|^N}\,dy+\rho_N u(x).
\end{equation}
Let $\Omega\subset\R^N$ be a bounded Lipschitz domain. Following \cite{CW,AGV}, we consider the Hilbert space
\begin{align*}
\HO:=\Big\{u\in L^2(\R^N):\ u=0\ \text{in }\R^N\setminus\Omega,\
\iint_{\R^N\times\R^N}|u(x)-u(y)|^2\,k(x-y)\,dx\,dy<\infty\Big\},
\end{align*}
equipped with the inner product
\[
\langle u,v\rangle_{\HO}:=\frac{c_N}{2}\iint(u(x)-u(y))(v(x)-v(y))k(x-y)\,dx\,dy
\]
and the induced norm
$\|u\|_{\HO}=\sqrt{\langle u,u\rangle_{\HO}}$. The quadratic form associated with $\Ldel$ on $\HO$ is given by
\begin{equation}\label{eq:z13}
\EL(u,v):=\langle u,v\rangle_{\HO}-T(u,v)+\rho_N\int uv\,dx,
\end{equation}
where
\[
T(u,v):=c_N\iint u(x)v(y)\,j(x-y)\,dx\,dy .
\]
On the Fourier side, whenever the integral converges absolutely, we define the corresponding quadratic form
\begin{align*}
\cE(u):=\int_{\R^N}2\ln|\xi|\,|\widehat u(\xi)|^2\,d\xi ,
\end{align*}
By \cite[eq.\ (2.10)]{HSS} (see also \cite{CW}), the identity $\EL(u,u)=\cE(u)$ holds for all $u\in C_c^\infty(\Omega)$. In Lemma~\ref{Lz1}, this identity is extended to the fractional Sobolev space $H^s_0(\Omega)$. The associated energy functional $E:H(\Omega)\to\R$ is defined by
\begin{equation}\label{eq:z14}
E(u):=\frac12\,\EL(u,u)-\frac\sigma2\int_\Omega u^2\ln|u|\,dx+\frac\sigma4\int_\Omega u^2\,dx ,\qquad u\in\HO.
\end{equation}
By Proposition~\ref{Pz6} below, $E$ is of class $C^1$ on $\HO$ for every $\sigma>0$, and its Fr\'echet derivative at $u\in\HO$ is given by
\begin{equation}\label{eq:z15}
E'(u)\phi =\mathcal E_L(u,\phi) -\sigma\int_\Omega u\ln|u|\,\phi\,dx, \qquad \forall\, \phi\in H(\Omega).
\end{equation}
We study this functional constrained to the $L^2$-sphere
\begin{align*}
S(c):=\{u\in\HO:\|u\|_{L^2(\Omega)}^2=c\},\qquad m(c):=\inf_{S(c)}E .
\end{align*}
Note that the third term in \eqref{eq:z14} is constant on $S(c)$. As established in Lemma~\ref{Lz4} below, all three integrals in \eqref{eq:z14} are finite on $\HO$.

For convenience, we summarize the necessary preliminary results alongside their exact references. Since the works \cite{AGV, CW, HSS, FJW} share the same normalization \eqref{eq:z2} of $\Ldel$, the constants quoted throughout this section are mutually consistent.

\begin{proposition}[{\cite[Theorems 1.1, 1.4, 3.1]{CW}}, {\cite[Lemma 2.7]{JW}}]
\label{Pz2}
Let $\Omega\subset\R^N$ be a bounded Lipschitz domain. Then:
\begin{enumerate}
\item[(i)] the operator $\Ldel$ satisfies \eqref{eq:z12} and \eqref{eq:z2} for
$u\in C_c^\beta(\R^N)$, with the constants \eqref{eq:z11};
\item[(ii)] the embedding $\HO\hookrightarrow L^2(\Omega)$ is compact;
\item[(iii)] $C_c^\infty(\Omega)$ is dense in $\HO$;
\item[(iv)] the eigenvalue problem
\[
\EL(u,{\phi})=\lambda\int u{\phi}\quad\text{for all}\quad{\phi}\in\HO
\]
admits a sequence of eigenvalues
$\lambda_1^L(\Omega)<\lambda_2^L(\Omega)\le\cdots\to+\infty$ and an $L^2$-orthonormal
basis of eigenfunctions $(e_i)_{i\in\N}\subset\HO$; the first eigenvalue is simple, may be
negative, and is finite. Moreover, the eigenvalues admit the Courant--Fischer
characterization
\begin{equation}\label{eq:z16}
\lambda_k^L(\Omega)=\min\Big\{\frac{\EL(u,u)}{\|u\|_{L^2}^2}:\ u\in\HO\setminus\{0\},\
\textstyle\int u\,e_i\,dx=0\ \text{for }i=1,\dots,k-1\Big\}.
\end{equation}
\end{enumerate}
\end{proposition}

\begin{proposition}[{\cite[Theorems 2.2 and 2.4]{AGV}}]\label{Pz3}
Let $\Omega\subset\R^N$ be a bounded Lipschitz domain. Then $\HO\hookrightarrow L^\varphi(\Omega)$
continuously, where $L^\varphi$ is the Orlicz space of $\varphi(t)=t^2\ln(e+t)$. This
embedding is not compact. If $\gamma$ is a generalized convex $\Phi$-function with $\lim_{t\to\infty}\gamma(t)/\varphi(t)=\infty$, then $\HO$ does not embed continuously into $L^\gamma(\Omega)$; in particular $\HO\not\hookrightarrow L^p(\Omega)$ for any $p>2$. If $\mathcal B$ is a generalized convex $\Phi$-function such that $\lim_{t\to0^+}\mathcal B(t)/t$ exists in $\R$ and $\lim_{t\to\infty}{\mathcal B}(t)/\varphi(t)=0$, then $\HO\hookrightarrow L^{\mathcal B}(\Omega)$ is compact, e.g.  for ${\mathcal B}(t)=t^2\ln^\beta(e+t)$ with $0\le\beta<1$.
\end{proposition}
The two negative statements are proved in \cite[Theorem~2.4]{AGV} for bounded convex domains. They hold for every bounded $\Omega$. After a translation, $\Omega$ contains a ball $B$ centred at the origin, and $H(B)\subset\HO$ and $L^\varphi(B)\subset L^\varphi(\Omega)$ with the same norms. A set bounded in $H(B)$ and unbounded in $L^\gamma(B)$ is therefore bounded in $\HO$ and unbounded in $L^\gamma(\Omega)$. If a sequence in $H(B)$ had a subsequence converging in $L^\varphi(\Omega)$, the limit would vanish outside $B$, so the subsequence would converge in $L^\varphi(B)$. The continuous embedding is the only part of Proposition~\ref{Pz3} used in our proofs. Its proof in \cite[Theorem~3.6]{AGV} uses only the logarithmic Sobolev inequality of Proposition~\ref{Pz4} and the bound $\iint_{\{|x-y|\ge1\}}|u(x)u(y)|\,|x-y|^{-N}\,dx\,dy\le|\Omega|\,\|u\|_{L^2}^2$ of \cite[Lemma~3.4]{HSS}. The other statements of Proposition~\ref{Pz3} are not used in the proofs; they show that $L^\varphi(\Omega)$ is optimal.

\begin{proposition}[{\cite[Theorem 3]{Bec}}, {\cite[Proposition 3.8]{HSS}}]\label{Pz4}
For every $u\in\HO$, $u\ne0$,
\begin{equation}\label{eq:z17}
\frac4N\int_\Omega\ln(|u|)\,u^2\,dx\ \le\ \EL(u,u)
+\frac4N\ln\big(\|u\|_{L^2}\big)\|u\|_{L^2}^2+a_N\|u\|_{L^2}^2 ,
\end{equation}
where the sharp constant $a_N$ is given explicitly by
\begin{equation}\label{eq:z18}
a_N=\frac2N\ln\frac{\Gamma(N)}{\Gamma(N/2)}-\ln(4\pi)-2\psi\Big(\frac N2\Big).
\end{equation}
We call \eqref{eq:z17} the logarithmic Sobolev inequality.
\end{proposition}
\begin{proposition}[{\cite[Theorem 3.2 and (3.4)]{HSS}}]\label{Pz5}
Let $\kappa_{N,s}$ denote the sharp constant in the fractional Sobolev inequality
\[
\|u\|_{L^{2^*_s}(\R^N)}^2\le\kappa_{N,s}\,\|u\|_{H^s(\R^N)}^2,
\]
where
$\|u\|_{H^s}^2=\int|\xi|^{2s}|\widehat u|^2\,d\xi$ and $2^*_s=\frac{2N}{N-2s}$,
$0<s<\min\{1,N/2\}$. Then
\begin{equation}\label{eq:z19}
\kappa_{N,s}=1+a_N\,s+o(s)\qquad(s\to0^+),
\end{equation}
with $a_N$ as in \eqref{eq:z18}. In \cite{HSS} the seminorm is written as $\frac{{C_{N,s}}}2\iint|u(x)-u(y)|^2|x-y|^{-N-2s}\,dx\,dy$ with the normalizing constant {$C_{N,s}$} of $(-\Delta)^s$; for this constant it equals $\int|\xi|^{2s}|\widehat u|^2\,d\xi$ by \cite[(1.1)--(1.2)]{FJW}.
\end{proposition}

The explicit statements depend on $a_N$ and $\rho_N$, and the sources use different normalizations of the Fourier transform and of $\Ldel$, so we record two checks. First, $a_N=\frac{d}{ds}\ln\kappa_{N,s}\big|_{s=0}$, where
\begin{align*}
\kappa_{N,s}=2^{-2s}\pi^{-s}\,\frac{\Gamma(\frac{N-2s}2)}{\Gamma(\frac{N+2s}2)}\Big(\frac{\Gamma(N)}{\Gamma(\frac N2)}\Big)^{2s/N}
\end{align*}
is the sharp constant of Proposition~\ref{Pz5} \cite{Lieb,CT}; this gives \eqref{eq:z18} and \eqref{eq:z19}. Second, $\rho_N=\tau'(0)$ for
\begin{align*}
\tau(s):=\frac{C_{N,s}}{s\,c_N}=\frac{4^s\,\Gamma(\frac N2+s)}{\Gamma(\frac N2)\,\Gamma(1-s)},
\end{align*}
where $C_{N,s}$ is the normalizing constant of $(-\Delta)^s$; this is the expansion $\tau(s)=1+\rho_Ns+o(s)$ of \cite[Lemma~2.1]{FJW} used in Section~\ref{sec:E}. Equation (2.9) of \cite{HSS} prints $\rho_N=2\ln2+\psi(\frac N2)+\gamma_E$; the sign of $\gamma_E$ there is a misprint, and the value \eqref{eq:z11} is the one proved in \cite[Theorem~1.1]{CW}. Laptev and Weth \cite{LW} work with $\frac12\Ldel$, so eigenvalue bounds taken from that source apply to $\frac12\lambda_k^L(\Omega)$; see \cite{HLW}. All of \cite{CW,HSS,AGV,FJW,HLW,CVeig} use the symbol $2\ln|\xi|$ adopted here.

Finally, for $0<s<\min\{1,\frac N2\}$ let $H^s_0(\Omega)$ be the closure of $C_c^\infty(\Omega)$ in $H^s(\R^N)$, and let
\begin{align*}
I_s(u):=\|u\|_{H^s(\R^N)}^2=\int_{\R^N}|\xi|^{2s}|\widehat u(\xi)|^2\,d\xi .
\end{align*}
The next lemma relates $I_s$ to $\EL$; part \textit{(ii)} is the limit \eqref{eq:z3} in weak form.

\begin{lemma}\label{Lz1}
Let $0<s<\min\{1,N/2\}$ and $u\in H^s_0(\Omega)$.
\begin{enumerate}
\item[(i)] $u\in\HO$, the integral $\cE(u)=\int_{\mathbb{R}^N} 2\ln|\xi|\,|\widehat u|^2d\xi$ converges absolutely, $\cE(u)=\EL(u,u)$, and
\begin{equation}\label{eq:z20}
\frac{I_s(u)-\|u\|_{L^2}^2}{s}\ \ge\ \EL(u,u).
\end{equation}
\item[(ii)]  As $t\to0^+$,
\begin{equation}\label{eq:z21}
\frac{I_t(u)-\|u\|_{L^2}^2}{t}\ \to\ \EL(u,u).
\end{equation}
\end{enumerate}
\end{lemma}

\begin{proof}
\textit{(i)} Since $e^x\ge1+x$ for all $x\in\R$, taking $x=s\ln\tau$ gives $\tau^s\geq 1+s\ln\tau$ for all $\tau>0$.  Setting $\tau=|\xi|^2$ gives
\begin{equation}\label{eq:z22}
\frac{|\xi|^{2s}-1}{s}\geq 2\ln|\xi|,
\qquad \xi\neq0.
\end{equation}
Since $\Omega$ is bounded and $u\in L^2(\Omega)$, we have $u\in L^1(\Omega)$.
Consequently, $\widehat u\in L^\infty(\mathbb{R}^N)$ with
$\|\widehat u\|_{L^\infty} \leq (2\pi)^{-N/2}\|u\|_{L^1}$.
Consider first the region $\{|\xi|<1\}$. We get
\begin{equation*}
\int_{\{|\xi|<1\}}
|\ln|\xi||\,|\widehat u(\xi)|^2\,d\xi
\leq \|\widehat u\|_{L^\infty}^2
\int_{\{|\xi|<1\}}|\ln|\xi||\,d\xi <\infty,
\end{equation*}
On $\{|\xi|\ge1\}$, \eqref{eq:z22} ensures that $0\le2\ln|\xi|\le\frac1s(|\xi|^{2s}-1)$. Hence, we obtain
\begin{align*}
\int_{\{|\xi|\geq1\}} 2\ln|\xi|\,|\widehat u(\xi)|^2\,d\xi
\leq \frac1s \int_{\mathbb{R}^N}
|\xi|^{2s}|\widehat u(\xi)|^2\,d\xi
= \frac1s I_s(u) <\infty.
\end{align*}
Hence, $\mathcal{E}(u)$ converges absolutely. Multiplying \eqref{eq:z22} by $|\widehat u(\xi)|^2$ and integrating over $\mathbb{R}^N$, we deduce
\begin{align*}
\frac1s \int_{\mathbb{R}^N} \bigl(|\xi|^{2s}-1\bigr)|\widehat u(\xi)|^2\,d\xi \geq \int_{\mathbb{R}^N}
2\ln|\xi|\,|\widehat u(\xi)|^2\,d\xi.
\end{align*}
By Plancherel's identity the left-hand side equals $(I_s(u)-\|u\|_{L^2}^2)/s$, so \eqref{eq:z20} follows once we show $\cE(u)=\EL(u,u)$ below. Next, observe that for $|x-y|<1$ one has $|x-y|^{-N}\le|x-y|^{-N-2s}$. Thus
\begin{align*}
\|v\|_{\HO}^2\le\frac{c_N}{2}\iint_{\R^N\times\R^N}\frac{|v(x)-v(y)|^2}{|x-y|^{N+2s}}\,dx\,dy=\frac{c_N}{C_{N,s}}\,I_s(v), \qquad v\in H^s_0(\Omega),
\end{align*}
where $C_{N,s}$ is the normalizing constant of $(-\Delta)^s$ and the equality is the standard identity between the Gagliardo seminorm and $I_s$ (see \cite[(1.1)--(1.2)]{FJW}). In particular $u\in\HO$, and $v\mapsto\EL(v,v)$ is continuous on $H^s_0(\Omega)$ for the $H^s$-norm, since $|T(v,v)|\le c_N\|v\|_{L^1}^2\le c_N|\Omega|\,\|v\|_{L^2}^2$ by $0\le j\le1$.

For $\phi\in C_c^\infty(\Omega)$, the identity $\cE(\phi)=\EL(\phi,\phi)$ is established in \cite[Theorem 1.1]{CW} (see also \cite[eq.\ (2.10)]{HSS}). For a general $u$, choose $\phi_n\in C_c^\infty(\Omega)$ such that $\phi_n\to u$ in $H^s(\R^N)$, which exist by the definition of $H^s_0(\Omega)$. By the continuity of $v\mapsto\EL(v,v)$ on $H^s_0(\Omega)$ shown above, $\EL(\phi_n,\phi_n)\to\EL(u,u)$. On the Fourier side, $\phi_n\to u$ in $L^2$ and in $L^1(\Omega)$, hence $\widehat\phi_n\to\widehat u$ in $L^2$ and in $L^\infty$. The low-frequency part of $\cE(\phi_n)$ therefore converges by the uniform convergence, while the high-frequency part converges using
\begin{align*}
0\le 2\ln|\xi|
\le \frac{1}{s}\bigl(|\xi|^{2s}-1\bigr) \qquad \text{ and } \qquad
I_s(\phi_n-u)\to0.
\end{align*}
Thus $\cE(\phi_n)\to\cE(u)$, and passing to the limit yields
$ \cE(u)=\EL(u,u).$

\noindent\textit{(ii)} For $\tau>0$ let $h_t(\tau):=(\tau^t-1)/t$. Then $h_t(\tau)\to\ln\tau$ as $t\to0^+$, and, since $t\mapsto\tau^t$ is convex, $t\mapsto h_t(\tau)$ is nondecreasing. Hence, for $0<t\le s$, we have $|h_t(\tau)|\le|\ln\tau|$ if $0<\tau\le1$, and $0\le h_t(\tau)\le h_s(\tau)\le\tau^s/s$ if $\tau\ge1$. Since $\widehat u$ is bounded and $I_s(u)<\infty$, both bounds are integrable against $|\widehat u(\xi)|^2$ with $\tau=|\xi|^2$, and dominated convergence gives
\begin{align*}
\frac{I_t(u)-\|u\|_{L^2}^2}t=\int_{\R^N}h_t(|\xi|^2)\,|\widehat u(\xi)|^2\,d\xi\ \to\ \int_{\R^N}2\ln|\xi|\,|\widehat u(\xi)|^2\,d\xi=\cE(u)=\EL(u,u).
\end{align*}
\end{proof}

\subsection{Orlicz spaces and nonlinearity estimates}
\label{sec:orlicz}

In this subsection, we collect the auxiliary real-analytic and Orlicz space estimates needed to control the logarithmic nonlinearity.
\begin{lemma}\label{Lz2}
For every $0<t\le1$, the following hold:
\begin{equation*}
t|\ln t|\le\tfrac1e, \qquad t^2|\ln t|\le\tfrac1{2e}, \qquad t^2|\ln t|\le\tfrac te,
\end{equation*}
\begin{equation*}
\sqrt t\,|\ln t|\le\tfrac2e, \qquad t^2(\ln t)^2\le\tfrac1{e^2}.
\end{equation*}
\end{lemma}

\begin{proof}
The map $t\mapsto t^\alpha|\ln t|$ on $(0,1]$ attains its maximum at $t=e^{-1/\alpha}$,
with value $1/(e\alpha)$. Taking $\alpha=1,2,\tfrac12$ gives the first, second and fourth
bounds. The third follows from the first: $t^2|\ln t|=t\cdot t|\ln t|\le t/e$. The last
bound is the square of the first.
\end{proof}

We first show that the function $\varphi$ satisfies the quantitative $\Delta_2$-condition.

\begin{lemma}\label{Lz3}
The function $\varphi$ is convex, increasing, and satisfies $\varphi(0)=0$. Furthermore:
\begin{enumerate}
\item[(i)] for all
$t\ge0$, ${\eta}\ge1,$
\[
t\varphi'(t)\le3\varphi(t)\quad\text{and}\quad\varphi({\eta} t)\le{\eta}^3\varphi(t).
\]
In particular, $\varphi(a+b)\le8\big(\varphi(a)+\varphi(b)\big)$ for all $a,~b>0$;
\item[(ii)] for every $\varepsilon>0$, there exists a constant $C_\varepsilon>0$ such that
\[
\big|\varphi(|a+b|)-\varphi(|a|)\big|\le\varepsilon\varphi(|a|)+C_\varepsilon\varphi(|b|)\quad\text{for all}\quad a,b\in\R.
\]
\end{enumerate}
\end{lemma}

\begin{proof}
Convexity and monotonicity are elementary.

\noindent\textit{(i)} Since $\varphi'(t)=2t\ln(e+t)+\frac{t^2}{e+t}$, we have $t\varphi'(t)=2\varphi(t)+\frac{t^3}{e+t}\le3\varphi(t)$. Hence $\frac{d}{d\eta}\ln\varphi(\eta t)\le\frac3\eta$ for $\eta\ge1$ and $t>0$, and integration from $1$ to $\eta$ gives $\varphi(\eta t)\le\eta^3\varphi(t)$. With $\eta=2$, $\varphi(a+b)\le\varphi(2\max\{a,b\})\le8(\varphi(a)+\varphi(b))$.

\noindent\textit{(ii)} Let $\delta:=\min\{1,\varepsilon/12\}$. If $|b|\le\delta|a|$, the mean value theorem, the monotonicity of $\varphi'$ and \textit{(i)} give
\begin{align*}
\big|\varphi(|a+b|)-\varphi(|a|)\big|\le\varphi'\big((1+\delta)|a|\big)\,|b|\le\frac{3\varphi((1+\delta)|a|)}{(1+\delta)|a|}\,\delta|a|\le3\delta(1+\delta)^2\varphi(|a|)\le\varepsilon\varphi(|a|).
\end{align*}
If $|b|>\delta|a|$, then $|a|+|b|\le(1+\delta^{-1})|b|$, and by \textit{(i)}, $|\varphi(|a+b|)-\varphi(|a|)|\le\varphi(|a|+|b|)+\varphi(|a|)\le[(1+\delta^{-1})^3+\delta^{-3}]\varphi(|b|)$.
\end{proof}

The integrand $u^2\ln|u|$ changes sign across the level set $\{|u|=1\}$. In the next lemma, we decompose this term and control it by the modular $\varrho$ and the $L^1$ norm.

\begin{lemma}\label{Lz4}
Let $\Omega\subseteq\R^N$ be an arbitrary domain, and let $u\in L^1\cap L^2(\Omega)$ satisfy $\varrho(u)<\infty$.
Then $u^2\ln|u|\in L^1(\Omega)$ and
\begin{equation}\label{eq:z23}
\int_\Omega u^2\ln|u|\,dx=\varrho(u)-{\mathcal K}(u),\qquad
0\le{\mathcal K}(u)\le e\,\|u\|_{L^1},\qquad
\int_{\{|u|\le1\}}u^2\big|\ln|u|\big|\,dx\le\frac1e\|u\|_{L^1}.
\end{equation}
If, in addition, $|\Omega|<\infty$, then every $u\in L^\varphi(\Omega)$ satisfies $\varrho(u)<\infty$ and $u\in L^1$ automatically,
and the integral above satisfies the bound
\[
\int_{\{|u|<1\}}u^2\big|\ln |u|\big|\le\frac{|\Omega|}{2e}.
\]
\end{lemma}

\begin{proof}
For any $t>0$, the elementary identity $t^2\ln(e+t)=t^2\ln t+t^2\ln(1+e/t)$, yields \eqref{eq:z23}
pointwise. Applying the standard inequality $\ln(1+\tau)\le\tau$ with $\tau=e/|u|$, we get
\[
u^2\ln\big(1+\frac{e}{|u|}\big)\le e|u|,
\]
which proves the bound on ${\mathcal K}(u)$. The negative part of $u^2\ln|u|$ is supported on $\{|u|\le1\}$, where Lemma~\ref{Lz2} gives $u^2|\ln|u||\le\min\{|u|/e,\,1/(2e)\}$ pointwise. Finally,  $|u^2\ln|u||\le\varphi(|u|)+e|u|$ pointwise, so
$u^2\ln|u|\in L^1$. Now let $|\Omega|<\infty$ and $u\in L^\varphi(\Omega)$, and choose $k\ge1$ with $k>\|u\|_{L^\varphi}$, so that $\varrho(u/k)\le1$. By Lemma~\ref{Lz3}\textit{(i)}, $\varrho(u)\le k^3\varrho(u/k)\le k^3$. Since $u^2\le\varphi(|u|)$ and $|u|\le1+\varphi(|u|)$, we get $u\in L^2(\Omega)$ and $\|u\|_{L^1}\le|\Omega|+\varrho(u)$. The last bound in the statement follows from $u^2|\ln|u||\le\frac1{2e}$ on $\{|u|<1\}$.
\end{proof}

We next prove a Brezis--Lieb lemma for the modular $\varrho$.
\begin{lemma}\label{Lz5}
Let $(f_n)$ be a sequence such that $\sup_n\varrho(f_n)<\infty$, let $\varrho(f)<\infty$, and assume that $f_n\to f$
almost everywhere. Setting $g_n:=f_n-f$, we have
\[
\ \varrho(f_n)-\varrho(g_n)-\varrho(f)\to0.
\]
\end{lemma}
\begin{proof}
We follow the framework of Brezis and Lieb~\cite{BL} utilizing Lemma~\ref{Lz3}\textit{(ii)} (see also \cite{FBS}
for a general Orlicz version). Fix $\varepsilon>0$ and define
\[
W_n:=\big(\,|\varphi(|f_n|)-\varphi(|g_n|)-\varphi(|f|)|-\varepsilon\varphi(|g_n|)\big)^+.
\]
Applying Lemma~\ref{Lz3}\textit{(ii)} with $a=g_n$, $b=f$ gives
\[
|\varphi(|f_n|)-\varphi(|g_n|)|\le\varepsilon\varphi(|g_n|)+C_\varepsilon\varphi(|f|),
\]
which implies that $0\le W_n\le(1+C_\varepsilon)\varphi(|f|)\in L^1$. Since $g_n\to0$ a.e., $W_n\to0$
a.e., and the dominated convergence gives $\int W_n\to0$. Moreover, setting $a=f_n$ and $b=-f$
in Lemma~\ref{Lz3}\textit{(ii)} gives $\sup_n\varrho(g_n)<\infty$. Consequently,
\[
\int|\varphi(|f_n|)-\varphi(|g_n|)-\varphi(|f|)|\le\int W_n+\varepsilon\sup_n\varrho(g_n).
\]
Passing first to the limit $n\to\infty$ and then letting $\varepsilon\to0$ concludes the proof.
\end{proof}
As a consequence, the logarithmic term splits along sequences that converge almost everywhere and in $L^1$.
\begin{lemma}\label{Lz6}
Let $\Omega\subseteq\R^N$, and let $(u_n)$ be a sequence satisfying $\sup_n\varrho(u_n)<\infty$ and
$\sup_n\|u_n\|_{L^1}<\infty$. If $u_n\to u$ almost everywhere and in $L^1(\Omega)$, then, setting $v_n=u_n-u$
\begin{align*}
\int_\Omega u_n^2\ln|u_n|\,dx
=\int_\Omega u^2\ln|u|\,dx+\int_\Omega v_n^2\ln|v_n|\,dx+o(1)\quad\text{as}~n\to\infty.
\end{align*}
\end{lemma}
\begin{proof}
In view of \eqref{eq:z23}, it suffices to show that
\[
\varrho(u_n)=\varrho(u)+\varrho(v_n)+o(1), \quad {\mathcal K}(u_n)\to {\mathcal K}(u)\quad\text{and}\quad
{\mathcal K}(v_n)\to0.
\]
The modular splitting is provided by Lemma~\ref{Lz5}, where $\varrho(u)<\infty$ by Fatou's Lemma. The
third follows from $0\le {\mathcal K}(v_n)\le e\|v_n\|_{L^1}\to0$. For the second, note
$0\le u_n^2\ln(1+e/|u_n|)\le e|u_n|$ holds pointwise. Since $u_n\to u$ in $L^1$, the family
$\{e|u_n|\}$ is uniformly integrable and tight, hence so is
$\{u_n^2\ln(1+e/|u_n|)\}$, and these functions converge a.e.\ to $u^2\ln(1+e/|u|)$.
Vitali's convergence theorem ensures that ${\mathcal K}(u_n)\to {\mathcal K}(u)$.
\end{proof}
We now compare the modular $\varrho$ with the Luxemburg norm.
\begin{lemma}\label{Lz7}
Let $w\in L^\varphi$ with Luxemburg norm $\|w\|_{L^\varphi}$. Then
\[
\varrho(w)\le\max\big(\|w\|_{L^\varphi},\|w\|_{L^\varphi}^3\big).
\]
Conversely, if
$\varrho(w_n)\to0$, then $\|w_n\|_{L^\varphi}\to0$ as $n\to\infty$.
\end{lemma}
\begin{proof}
Set ${\nu}:=\|w\|_{L^\varphi}$, so that $\int\varphi(|w|/ {\nu})\le1$. If $ {\nu}\ge1$, Lemma~\ref{Lz3}\textit{(i)} implies
\[
{\varphi(|w|)=\varphi(\nu\,|w|/\nu)\le \nu^3\varphi(|w|/\nu)},
\]
whence
$\varrho(w)\le {\nu}^3$. If ${\nu}<1$, convexity and $\varphi(0)=0$ yield
$\varphi(|w|)\le {\nu}\varphi(|w|/ {\nu})$, which implies $\varrho(w)\le {\nu}$. Conversely, suppose that $\varrho(w_n)\to0.$ For any fixed $k\ge1$, $\int\varphi(k|w_n|)\le k^3\varrho(w_n)\to0$, so $\int\varphi(k|w_n|)\le1$ for large
$n$, i.e.\ $\|w_n\|_{L^\varphi}\le1/k$. Letting $k\to\infty$ shows that $\|w_n\|_{L^\varphi}\to0$.
\end{proof}

On sets of finite measure, the nonlinearity is uniformly integrable along sequences with bounded modular.

\begin{lemma}\label{Lz9}
Let $|\Omega|<\infty$, and let $(u_n)$ be a sequence satisfying $C_\varphi:=\sup_n\varrho(u_n)<\infty$. Then
the family $\{u_n\ln|u_n|\}_n$ is uniformly integrable on $\Omega$.
\end{lemma}
\begin{proof}
By Lemma~\ref{Lz2}, $|t\ln|t||\le\frac1e$ for $|t|\le1$, whereas
$|t\ln|t||\le|t|\ln(e+|t|)$ for $|t|\ge1$. For any measurable subset $A\subseteq\Omega$ and any threshold $M\ge1$, we estimate
\begin{align*}
\int_A|u_n\ln|u_n||\,dx
&\le\frac{|A|}e+\int_{A\cap\{|u_n|\le M\}}|u_n|\ln(e+|u_n|)\,dx
+\int_{\{|u_n|>M\}}\frac{u_n^2\ln(e+|u_n|)}{M}\,dx\\
&\le|A|\Big(\frac1e+M\ln(e+M)\Big)+\frac{C_\varphi}{M}.
\end{align*}
Given $\varepsilon>0$, choose $M=\max\{1,2C_\varphi/\varepsilon\}$ and then
\[
|A|\le\varepsilon/\big(2(\frac1e+M\ln(e+M))\big),
\]
proving uniform integrability.
\end{proof}

We now show that $u\ln|u|$ lies in the dual of $L^\varphi(\Omega)$. Recall that $\Psi(t)=t^2/\ln(e+t)$. An elementary computation shows that $\Psi$ is increasing on $[0,\infty)$, and clearly $\Psi(2t)\le4\Psi(t)$. For a measurable function $h$ on $\Omega$ we set
\begin{align*}
[h]_\Psi:=\inf\Big\{k>0:\ \int_{\Omega}\Psi\big(|h|/k\big)\,dx\le1\Big\},
\end{align*}
and we write $f(t):=t\ln|t|$ for $t\neq0$, $f(0):=0$.

\begin{lemma}\label{Lz10}
The following hold.
\begin{enumerate}
\item[(i)] $ab\le2\Psi(a)+2\varphi(b)$ for all $a,b\ge0$.
\item[(ii)] If $[h]_\Psi<\infty$ and $g\in L^\varphi$, then $\int_{\Omega}|hg|\,dx\le4[h]_\Psi\|g\|_{L^\varphi}$.
\item[(iii)] If $Q:=\int_{\Omega}\Psi(|h|)\,dx<\infty$, then $[h]_\Psi\le\max\{Q^{1/2},Q\}$.
\item[(iv)] $\Psi(|f(t)|)\le\varphi(|t|)$ for $|t|\ge1$, and $\Psi(|f(t)|)\le e^{-2}$ for $|t|<1$.
\end{enumerate}
\end{lemma}

\begin{proof}
\textit{(i)} We may assume $b>0$. If $a\le2b\ln(e+b)$, then $ab\le2b^2\ln(e+b)=2\varphi(b)$. Otherwise $r:=a/b>2\ln(e+b)\ge2$. Since $e+rb\le(e+b)(1+r)$ and $\ln(1+r)\le r$,
\begin{align*}
b\ln(e+a)\le b\ln(e+b)+b\ln(1+r)<\frac a2+a<2a ,
\end{align*}
so $ab\le2a^2/\ln(e+a)=2\Psi(a)$.

\noindent\textit{(ii)} If $[h]_\Psi=0$, then $h=0$ a.e. Otherwise, by monotone convergence, $\int_{\Omega}\Psi(|h|/[h]_\Psi)\,dx\le1$, and likewise $\int_{\Omega}\varphi(|g|/\|g\|_{L^\varphi})\,dx\le1$.  We apply \textit{(i)} with $a=|h|/[h]_\Psi$ and $b=|g|/\|g\|_{L^\varphi}$ and integrate.

\noindent\textit{(iii)} For $k\ge1$ we have $\ln(e+t)\le\ln k+\ln(e+t/k)\le k\ln(e+t/k)$, hence $\Psi(t/k)\le\Psi(t)/k$. For $0<k\le1$ we have $\ln(e+t/k)\ge\ln(e+t)$, hence $\Psi(t/k)\le\Psi(t)/k^2$. Taking $k=Q$ if $Q\ge1$ and $k=Q^{1/2}$ if $0<Q<1$ gives $\int_{\Omega}\Psi(|h|/k)\,dx\le1$.

\noindent\textit{(iv)} Let $|t|\ge1$ and $\tau:=|t|\ln(e+|t|)$, so that $|f(t)|\le\tau$ and $\tau\ge|t|$. Since $\Psi$ is increasing,
\begin{align*}
\Psi(|f(t)|)\le\Psi(\tau)=\frac{t^2\ln^2(e+|t|)}{\ln(e+\tau)}\le t^2\ln(e+|t|)=\varphi(|t|).
\end{align*}
For $|t|<1$, the bound $\Psi(x)\le x^2$ for $x\ge0$ and Lemma~\ref{Lz2} give $\Psi(|f(t)|)\le t^2(\ln|t|)^2\le e^{-2}$.
\end{proof}

The G\^ateaux differentiability of the logarithmic term is proved in \cite[Lemma~3.9]{HSS}. Lemma~\ref{Lz10} gives the boundedness of $\phi\mapsto\int_\Omega u\ln|u|\,\phi\,dx$ on $\HO$ and the continuity of $E'$ in $\HO^*$, which are not in \cite{HSS}. Let $C_{\rm emb}$ be the norm of the embedding $\HO\hookrightarrow L^\varphi(\Omega)$ of Proposition~\ref{Pz3}.

\begin{proposition}\label{Pz6}
Let $\Omega\subset\R^N$ be a bounded Lipschitz domain and $\sigma>0$. Then $E\in C^1(\HO,\R)$, and $E'$ is given by \eqref{eq:z15}. Moreover, for all $u,\phi\in\HO$,
\begin{equation}\label{eq:z24}
\Big|\int_\Omega u\ln|u|\,\phi\,dx\Big|\le4C_{\rm emb}\,[f(u)]_\Psi\,\|\phi\|_{\HO},\qquad \int_\Omega\Psi(|f(u)|)\,dx\le\varrho(u)+\frac{|\Omega|}{e^2}<\infty .
\end{equation}
\end{proposition}

\begin{proof}
Let $u\in\HO$. The second inequality in \eqref{eq:z24} follows from Lemma~\ref{Lz10}\textit{(iv)}, and
$\varrho(u)<\infty$ by Proposition~\ref{Pz3} and Lemma~\ref{Lz7}. Hence $[f(u)]_\Psi<\infty$ by Lemma~\ref{Lz10}\textit{(iii)}, and the first inequality follows from Lemma~\ref{Lz10}\textit{(ii)} and Proposition~\ref{Pz3}.
By \cite[Lemma~3.9]{HSS}, $E$ is G\^ateaux differentiable with derivative \eqref{eq:z15}.
Finally, let $u_n\to u$ in $\HO$. The quadratic part of $E'$ is continuous. By Lemma~\ref{Lz10}\textit{(ii)}, \textit{(iii)} and Proposition~\ref{Pz3}, it suffices to show that $\int\Psi(|f(u_n)-f(u)|)\to0$. Take any subsequence. By Proposition~\ref{Pz3} and Lemma~\ref{Lz7}, $\varrho(u_n-u)\to0$; passing to a further subsequence, $u_n\to u$ a.e. Since $\Psi$ is increasing and $\Psi(2t)\le4\Psi(t)$, Lemma~\ref{Lz10}\textit{(iv)} gives
\begin{align*}
\Psi\big(|f(u_n)-f(u)|\big)\le4\Psi(|f(u_n)|)+4\Psi(|f(u)|)\le4\varphi(|u_n|)+4\varphi(|u|)+\frac8{e^2}.
\end{align*}
By Lemma~\ref{Lz3}\textit{(ii)} with $\varepsilon=1$, $\varphi(|u_n|)\le2\varphi(|u|)+C_\varepsilon\varphi(|u_n-u|)$, and $\varphi(|u_n-u|)\to0$ in $L^1(\Omega)$. Hence the right-hand side is uniformly integrable on the bounded set $\Omega$, and Vitali's theorem gives $\int\Psi(|f(u_n)-f(u)|)\to0$ along the subsequence. Since the subsequence was arbitrary, $E'(u_n)\to E'(u)$ in $\HO^*$. A functional with a continuous G\^ateaux derivative is of class $C^1$ \cite[Proposition 1.3]{Wil}.
\end{proof}

\section{\texorpdfstring{Normalized ground states}{Normalized ground states}}\label{sec:GS}
\subsection{The scaling law and the fixed-frequency problem}\label{sec:A}

In this subsection, we prove the scaling law and use it to reduce \eqref{eq:z4} to the fixed-frequency problem \eqref{eq:z9}. We only use that $\HO$ is a vector space on which the three integrals in \eqref{eq:z14} are finite by Lemma~\ref{Lz4} and Proposition~\ref{Pz3}.
\begin{proposition}\label{Pz7}
Let $\sigma\in\R$ and let $\Omega\subset\R^N$ be a bounded Lipschitz domain. Then for all $u\in\HO$ and all $t>0$,
\begin{equation}\label{eq:z25}
E(tu)=t^2E(u)-\frac\sigma2\,t^2(\ln t)\,\|u\|_{L^2}^2 ,
\end{equation}
and consequently
\begin{equation}\label{eq:z26}
m(c)=c\,m(1)-\frac{\sigma}{4}\,c\ln c\qquad\text{for every }c>0,
\end{equation}
whenever $m(1)>-\infty$. Moreover, if $\sigma>0$, then every weak solution $u\in S(c)$ of \eqref{eq:z4} satisfies
\begin{equation}\label{eq:z27}
E(u)=\frac{\lambda c}2+\frac{\sigma c}4 ;
\end{equation}
in particular all normalized ground states at mass $c$ share the multiplier $\lambda(c)=2m(1)-\frac\sigma2(\ln c+1)$, and $c\mapsto\lambda(c)$ is a strictly decreasing bijection of $(0,\infty)$ onto $\R$.
\end{proposition}

\begin{proof}
Since $\ln|tu|=\ln t+\ln|u|$, we have $\int_\Omega(tu)^2\ln|tu|\,dx=t^2\int_\Omega u^2\ln|u|\,dx+t^2(\ln t)\|u\|_{L^2}^2$, and the other two terms of \eqref{eq:z14} are quadratic; this gives \eqref{eq:z25}. Since $u\mapsto\sqrt c\,u$ maps $S(1)$ onto $S(c)$ and $E(\sqrt c\,u)=cE(u)-\frac\sigma4c\ln c$ for $u\in S(1)$, \eqref{eq:z26} follows. Now let $u\in S(c)$ be a weak solution of \eqref{eq:z4}, that is,
\begin{equation}\label{eq:z28}
\EL(u,\phi)=\sigma\int_\Omega u\ln|u|\,\phi\,dx+\lambda\int_\Omega u\phi\,dx \qquad\text{for all }\phi\in\HO.
\end{equation}
Taking $\phi=u$, which is allowed by Lemma~\ref{Lz4}, gives $\EL(u,u)=\sigma\int_\Omega u^2\ln|u|\,dx+\lambda c$, and inserting this in \eqref{eq:z14} gives \eqref{eq:z27}. If $u$ is a minimizer, then $E(u)=m(c)$, so $\lambda=\frac{2m(c)}c-\frac\sigma2=2m(1)-\frac\sigma2(\ln c+1)$ by \eqref{eq:z26}, and this is a strictly decreasing bijection of $c\in(0,\infty)$ onto $\R$.
\end{proof}

We now remove the multiplier. Let
\begin{equation}\label{eq:z30}
\mathcal N_0:=\Big\{v\in\HO\setminus\{0\}:\ \EL(v,v)=\sigma\int_\Omega v^2\ln|v|\,dx\Big\},\qquad \ell_\sigma:=\inf_{\mathcal N_0}E .
\end{equation}
Every nontrivial weak solution of \eqref{eq:z9} lies in $\mathcal N_0$, and a least-energy solution of \eqref{eq:z9} is a solution that minimizes $E$ on $\mathcal N_0$. With $\mu=\sigma$, $E$ is the functional $J_0$ of \cite[(2.11)]{HSS}, so these are the notions of \cite{HSS}. For $v\in\mathcal N_0$ we have $E(v)=\frac\sigma4\|v\|_{L^2}^2$.

\begin{proposition}\label{Pz8}
Let $\Omega\subset\R^N$ be a bounded Lipschitz domain, $\sigma>0$ and $c>0$.
\begin{enumerate}
\item[(i)] A pair $(u,\lambda)\in\HO\times\R$ solves \eqref{eq:z4} weakly if and only if $v:=e^{\lambda/\sigma}u$ solves \eqref{eq:z9} weakly. In particular, if $v\neq0$ solves \eqref{eq:z9}, then $\sqrt c\,v/\|v\|_{L^2}\in S(c)$ is a normalized solution with multiplier $\lambda=-\frac\sigma2\ln\big(c/\|v\|_{L^2}^2\big)$.
\item[(ii)] For $u\in S(1)$ put $t_u:=\exp\big(\frac{2E(u)}\sigma-\frac12\big)$. The map $u\mapsto t_uu$ is a bijection from $S(1)$ onto $\mathcal N_0$ with inverse $v\mapsto v/\|v\|_{L^2}$, and
\begin{equation}\label{eq:z31}
E(t_uu)=\frac\sigma4\exp\Big(\frac{4E(u)-\sigma}\sigma\Big),\qquad u\in S(1).
\end{equation}
\item[(iii)] If $m(1)>-\infty$, then $\ell_\sigma=\frac\sigma4\exp\big(\frac{4m(1)-\sigma}\sigma\big)>0$, and $v$ minimizes $E$ on $\mathcal N_0$ if and only if $v/\|v\|_{L^2}$ minimizes $E$ on $S(1)$. Moreover, for every $c>0$,
\begin{equation}\label{eq:z32}
m(c)=\frac{\sigma c}4\Big(1+\ln\frac{4\ell_\sigma}{\sigma c}\Big),\qquad \lambda(c)=\frac\sigma2\ln\frac{4\ell_\sigma}{\sigma c},
\end{equation}
and the normalized ground states at mass $c$ are exactly the functions $\sqrt c\,v/\|v\|_{L^2}$, where $v$ is a least-energy solution of \eqref{eq:z9}.
\item[(iv)] For $\lambda\in\R$ let $J_\lambda(u):=E(u)-\frac\lambda2\|u\|_{L^2}^2$, the energy of $\Ldel u=\sigma u\ln|u|+\lambda u$, and let
\[
\mathcal N_\lambda:=\{u\in\HO\setminus\{0\}:\ \EL(u,u)=\sigma\int_\Omega u^2\ln|u|\,dx+\lambda\|u\|_{L^2}^2\}.
\]
Then $v\mapsto e^{-\lambda/\sigma}v$ is a bijection from $\mathcal N_0$ onto $\mathcal N_\lambda$, and $J_\lambda(e^{-\lambda/\sigma}v)=e^{-2\lambda/\sigma}E(v)$. In particular, $J_\lambda$ attains its infimum on $\mathcal N_\lambda$ if and only if $E$ attains $\ell_\sigma$ on $\mathcal N_0$.
\end{enumerate}
\end{proposition}

\begin{proof}
\textit{(i)} For $\phi\in\HO$ we have $\EL(v,\phi)=e^{\lambda/\sigma}\EL(u,\phi)$ and, since $\ln|v|=\frac\lambda\sigma+\ln|u|$ where $u\neq0$,
\begin{align*}
\sigma\int_\Omega v\ln|v|\,\phi\,dx=e^{\lambda/\sigma}\int_\Omega\big(\sigma u\ln|u|+\lambda u\big)\phi\,dx .
\end{align*}
This proves the equivalence. For the second statement we choose $\lambda$ with $e^{-\lambda/\sigma}=\sqrt c/\|v\|_{L^2}$.

\noindent\textit{(ii)} Let $u\in S(1)$ and $t>0$. By \eqref{eq:z25}, $tu\in\mathcal N_0$ if and only if $\sigma\ln t=\EL(u,u)-\sigma\int_\Omega u^2\ln|u|\,dx=2E(u)-\frac\sigma2$, that is, $t=t_u$. If $v\in\mathcal N_0$, then $v=\|v\|_{L^2}u$ with $u=v/\|v\|_{L^2}\in S(1)$, so $\|v\|_{L^2}=t_u$. Hence the map is a bijection with the stated inverse, and $E(t_uu)=\frac\sigma4t_u^2$, which is \eqref{eq:z31}.

\noindent\textit{(iii)} The right-hand side of \eqref{eq:z31} is increasing in $E(u)$. By \textit{(ii)}, $\ell_\sigma=\frac\sigma4\exp\big(\frac{4m(1)-\sigma}\sigma\big)$, and the minimizers correspond as stated. Solving for $m(1)$ and inserting the result in \eqref{eq:z26} and in the formula for $\lambda(c)$ in Proposition~\ref{Pz7} gives \eqref{eq:z32}. By \eqref{eq:z25}, $u\in S(c)$ is a normalized ground state if and only if $w:=u/\sqrt c$ minimizes $E$ on $S(1)$, and then $w$ solves \eqref{eq:z4} with a multiplier $\lambda$ (Proposition~\ref{Pz10}). By \eqref{eq:z27} with $c=1$, $\lambda=2E(w)-\frac\sigma2$, so $e^{\lambda/\sigma}=t_w$, and by \textit{(i)} the minimizer $t_ww$ of $E$ on $\mathcal N_0$ solves \eqref{eq:z9}. Conversely, a least-energy solution $v$ gives the minimizer $v/\|v\|_{L^2}$ on $S(1)$. This proves the last assertion.

\textit{(iv)} Let $v\in\HO\setminus\{0\}$ and $u:=e^{-\lambda/\sigma}v$. Then
\[
\EL(u,u)=e^{-2\lambda/\sigma}\EL(v,v) \quad\text{ and } \quad\int_\Omega u^2\ln|u|\,dx=e^{-2\lambda/\sigma}\big(\int_\Omega v^2\ln|v|\,dx-\frac\lambda\sigma\|v\|_{L^2}^2\big).
\]
Hence $u\in\mathcal N_\lambda$ if and only if $v\in\mathcal N_0$. By \eqref{eq:z25} with $t=e^{-\lambda/\sigma}$, $E(u)=e^{-2\lambda/\sigma}\big(E(v)+\frac\lambda2\|v\|_{L^2}^2\big)$, so $J_\lambda(u)=e^{-2\lambda/\sigma}E(v)$.
\end{proof}

\subsection{Existence, compactness and rearrangement}\label{sec:B}
Throughout this subsection, $\sigma\in(0,\frac4N)$ unless stated otherwise, and $\theta=1-\frac{\sigma N}4\in(0,1)$.

We begin by establishing a two-sided comparison between the quadratic form $\EL$ and the Hilbert norm on $\HO$.
\begin{lemma}\label{Lz11}
There exists a constant $C_1=C_1(N,\Omega)>0$, such that for all $u,v\in\HO$,
\begin{align*}
|T(u,v)|\le c_N|\Omega|\,\|u\|_{L^2}\|v\|_{L^2},
\end{align*}
and
\begin{align*}
\|u\|_{\HO}^2-C_1\|u\|_{L^2}^2\ \le\ \EL(u,u)\ \le\ \|u\|_{\HO}^2+C_1\|u\|_{L^2}^2 .
\end{align*}
\end{lemma}
\begin{proof}
Since $0\le j\le1$, $|T(u,v)|\le c_N\|u\|_{L^1}\|v\|_{L^1}\le c_N|\Omega|\,\|u\|_{L^2}\|v\|_{L^2}$. The second claim follows from \eqref{eq:z13} with $C_1:=c_N|\Omega|+|\rho_N|$.
\end{proof}

Combining the logarithmic Sobolev inequality \eqref{eq:z17} with Lemma~\ref{Lz11} yields the coercivity and boundedness from below of the energy on $S(c)$.

\begin{proposition}\label{Pz9}
Let $\sigma>0$. For every $u\in S(c)\subset\HO$,
\begin{equation}\label{eq:z34}
E(u)\ \ge\ \frac\theta2\,\EL(u,u)-K(c),\qquad
K(c):=\frac\sigma4\,c\ln c+\Big(\frac{\sigma Na_N}8-\frac\sigma4\Big)c .
\end{equation}
If $0<\sigma<\frac4N$, then $E$ is bounded below, coercive on $S(c)$, and $m(c)\in\R$.
\end{proposition}

\begin{proof}
Since $\|u\|_{L^2}^2=c$, we have $\ln(\|u\|_{L^2})=\frac12\ln c$, and \eqref{eq:z17} takes the form
\begin{equation}\label{eq:z35}
\int_\Omega u^2\ln|u|\,dx\ \le\ \frac N4\,\EL(u,u)+\frac c2\ln c+\frac{Na_N}4\,c .
\end{equation}
Substituting \eqref{eq:z35} into the energy functional \eqref{eq:z14}, we deduce
\begin{align*}
E(u)\ \ge\ \frac12\EL(u,u)-\frac{\sigma N}8\EL(u,u)
-\frac{\sigma c}4\ln c-\frac{\sigma Na_N}8c+\frac{\sigma c}4 ,
\end{align*}
which proves \eqref{eq:z34}. Consequently,  from Lemma~\ref{Lz11} and
$\theta = 1- \frac{\sigma N}{4}>0$, we have
\[
E(u)\ge\frac\theta2\|u\|_{\HO}^2-\frac\theta2C_1c-K(c).
\]
Finally, $E(u)\in\R$ for every $u\in\HO$ by Proposition~\ref{Pz3} and Lemmas~\ref{Lz7} and \ref{Lz4}.
\end{proof}

With the coercivity established, we next prove that every minimizing sequence for $m(c)$ is relatively compact in $\HO$.

\begin{proof}[Proof of Proposition~\ref{Pz1}\textit{(i)}--\textit{(ii)}]
Part \textit{(i)} is Proposition~\ref{Pz9}. Let $(u_n)\subset S(c)$ with $E(u_n)\to m(c)$. By coercivity, $(u_n)$ is bounded in $\HO$, so, by Proposition~\ref{Pz2}\textit{(ii)}, for a subsequence $u_n\rightharpoonup u$ in $\HO$ and $u_n\to u$ in $L^2(\Omega)$, in $L^1(\Omega)$ and a.e. Thus $u\in S(c)$. Let $v_n:=u_n-u$. Since $\langle u,v_n\rangle_{\HO}\to0$ and $T$ is continuous in $L^2$ (Lemma~\ref{Lz11}), \eqref{eq:z13} gives
\begin{equation}\label{eq:z36}
\EL(u_n,u_n)=\EL(u,u)+\|v_n\|_{\HO}^2+o(1),\qquad
\EL(v_n,v_n)=\|v_n\|_{\HO}^2+o(1).
\end{equation}
By Proposition~\ref{Pz3} and Lemma~\ref{Lz7}, $\sup_n\varrho(u_n)<\infty$, so Lemma~\ref{Lz6} gives
\begin{equation}\label{eq:z37}
\int_\Omega u_n^2\ln|u_n|=\int_\Omega u^2\ln|u|+\int_\Omega v_n^2\ln|v_n|+o(1).
\end{equation}
By \eqref{eq:z17} for $v_n$, \eqref{eq:z36}, $\|v_n\|_{L^2}\to0$ and $t^2\ln t\to0$ as $t\to0^+$, we get $\int_\Omega v_n^2\ln|v_n|\le\frac N4\|v_n\|_{\HO}^2+o(1)$. Since $\|u_n\|_{L^2}^2=\|u\|_{L^2}^2=c$, it follows that
\begin{equation}\label{eq:z38}
E(u_n)=E(u)+\frac12\|v_n\|_{\HO}^2-\frac\sigma2\int_\Omega v_n^2\ln|v_n|+o(1)
\ \ge\ E(u)+\frac\theta2\,\|v_n\|_{\HO}^2+o(1).
\end{equation}
Hence $m(c)\ge E(u)+\frac\theta2\limsup_n\|v_n\|_{\HO}^2\ge m(c)$, so $E(u)=m(c)$ and $u_n\to u$ in $\HO$.
\end{proof}

We are now ready to derive the Euler--Lagrange equation and verify that $|u|$ is again a minimizer.

\begin{proposition}\label{Pz10}
Let $\sigma>0$ and let $u$ be a minimizer of $E$ on $S(c)$. Then for every $\phi\in\HO$,
\begin{equation}\label{eq:z39}
\EL(u,\phi)=\sigma\int_\Omega u\ln|u|\,\phi\,dx+\lambda\int_\Omega u\phi\,dx,
\qquad\text{where}\quad \lambda=\frac{2m(c)}c-\frac\sigma2 .
\end{equation}
\end{proposition}

\begin{proof}
Let $G(u):=\|u\|_{L^2}^2$. Since $E\in C^1(\HO,\R)$ (Proposition~\ref{Pz6}), $S(c)=G^{-1}(c)$ and $G'(u)u=2c\neq0$, the Lagrange multiplier rule gives $\lambda\in\R$ such that \eqref{eq:z39} holds. By \eqref{eq:z27}, $\lambda=\frac{2E(u)}c-\frac\sigma2=\frac{2m(c)}c-\frac\sigma2$.
\end{proof}

The next lemma shows that $\EL$ is negative on pairs of nonnegative functions with disjoint supports. It gives the last assertion of Proposition~\ref{Pz1}\textit{(iv)}, and it is used again in Section~\ref{sec:crit} and in the proof of Theorem~\ref{Tz1}\textit{(iii)}.

\begin{lemma}\label{Lz12}
Let $D\subset\R^N$ be a bounded Lipschitz domain, let $w\in H(D)$ satisfy $w\ge0$ and $w\neq0$, and let $\phi\in C_c^\infty(D)$ satisfy $\phi\ge0$ and $\phi\neq0$. If $w=0$ a.e.\ in an open set $V$ containing $\operatorname{supp}\phi$, then
\begin{equation}\label{eq:z41}
\EL(w,\phi)=-c_N\iint_{\R^N\times\R^N}\frac{w(x)\phi(y)}{|x-y|^N}\,dx\,dy<0 .
\end{equation}
In particular, if $(u,\lambda)$ is a normalized solution of \eqref{eq:z4}--\eqref{eq:z5} with $u\ge0$, then $u$ does not vanish a.e.\ on any nonempty open subset of $\Omega$.
\end{lemma}

\begin{proof}
Since $w\phi=0$ a.e., we have $(w(x)-w(y))(\phi(x)-\phi(y))=-w(x)\phi(y)-w(y)\phi(x)$ for a.e.\ $(x,y)$. If $w(x)\phi(y)\neq0$, then $x\notin V$ and $y\in\operatorname{supp}\phi$, so $|x-y|\ge\operatorname{dist}(\operatorname{supp}\phi,\R^N\setminus V)>0$. Hence all integrals below converge absolutely, and by \eqref{eq:z13} and the symmetry of $k$,
\begin{align*}
\EL(w,\phi)=-c_N\iint k(x-y)w(x)\phi(y)\,dx\,dy-c_N\iint j(x-y)w(x)\phi(y)\,dx\,dy+\rho_N\int w\phi\,dx .
\end{align*}
The last integral vanishes and $k(z)+j(z)=|z|^{-N}$, which gives the identity in \eqref{eq:z41}. Its integrand is nonnegative and positive on $\{w>0\}\times\{\phi>0\}$, a set of positive measure, so $\EL(w,\phi)<0$.

For the last assertion, suppose that $u=0$ a.e.\ in an open ball $B\subset\Omega$, and choose $\phi\in C_c^\infty(B)$ with $\phi\ge0$ and $\phi\neq0$. The right-hand side of \eqref{eq:z28} vanishes, because $u$ and $u\ln|u|$ vanish a.e.\ on $\operatorname{supp}\phi$. Since $u\neq0$, the left-hand side is negative by \eqref{eq:z41} with $D=\Omega$ and $V=B$. This is a contradiction.
\end{proof}

\begin{proof}[Proof of Proposition~\ref{Pz1}\textit{(iii)}--\textit{(iv)}]
Part \textit{(iii)} follows from Proposition~\ref{Pz10} and \eqref{eq:z32}. For \textit{(iv)}, which also follows from \cite[Theorem~1.2]{HSS} and Proposition~\ref{Pz8}\textit{(iii)}, let $u$ be a minimizer of $E$ on $S(c)$. Then $|u|\in S(c)$, and $\||u|\|_{\HO}\le\|u\|_{\HO}$ since $\big||u(x)|-|u(y)|\big|\le|u(x)-u(y)|$. Since $j\ge0$, $T(|u|,|u|)\ge T(u,u)$. By \eqref{eq:z13},
\begin{equation}\label{eq:z43}
\EL(|u|,|u|)\le\EL(u,u),\qquad\text{hence}\qquad E(|u|)\le E(u)=m(c).
\end{equation}
So $|u|$ is also a minimizer, and $\EL(|u|,|u|)=\EL(u,u)$. By \eqref{eq:z13} and $k(z)+j(z)=|z|^{-N}$,
\begin{equation}\label{eq:z44}
\EL(u,u)-\EL(|u|,|u|)=c_N\iint_{\R^N\times\R^N}\frac{|u(x)u(y)|-u(x)u(y)}{|x-y|^N}\,dx\,dy .
\end{equation}
The integrand is nonnegative, so $u(x)u(y)\ge0$ for a.e.\ $(x,y)$, and $\{u>0\}$ and $\{u<0\}$ cannot both have positive measure. The last assertion of \textit{(iv)} is Lemma~\ref{Lz12}.
\end{proof}

We close this subsection with the proof of Theorem~\ref{Tz1}; it combines the fractional P\'olya--Szeg\H o inequality with Lemma~\ref{Lz1}\textit{(ii)}.

\begin{proof}[Proof of Theorem~\ref{Tz1}\textit{(i)}]
Let first $u\in C_c^\infty(\Omega)$. Then $u^*$ vanishes outside a closed ball contained in $\Omega^*$, since $|\{u\neq0\}|<|\Omega|$. For $0<s<\min\{1,\frac N2\}$ we have $I_s(|u|)\le I_s(u)$, and $I_s(u^*)\le I_s(|u|)$ by the P\'olya--Szeg\H o inequality of Almgren and Lieb \cite[Theorem~9.2]{AL} for the Gagliardo seminorm. Hence $u^*\in H^s_0(\Omega^*)$ for these $s$, and, since $\|u^*\|_{L^2}=\|u\|_{L^2}$,
\begin{align*}
\frac{I_s(u^*)-\|u^*\|_{L^2}^2}s\le\frac{I_s(u)-\|u\|_{L^2}^2}s,\qquad 0<s<\min\{1,\tfrac N2\} .
\end{align*}
By Lemma~\ref{Lz1}, applied in $\Omega$ and in $\Omega^*$, we have $u^*\in H(\Omega^*)$, and the two sides tend to $\EL(u^*,u^*)$ and $\EL(u,u)$ as $s\to0^+$. This proves the claim for $u\in C_c^\infty(\Omega)$.

For general $u\in\HO$, choose $u_n\in C_c^\infty(\Omega)$ with $u_n\to u$ in $\HO$ (Proposition~\ref{Pz2}\textit{(iii)}). Since the symmetrization is nonexpansive in $L^2$ \cite[Theorem 3.5]{LL}, $u_n^*\to u^*$ in $L^2(\R^N)$. By Lemma~\ref{Lz11} in $\Omega^*$ and the first step, $\|u_n^*\|^2_{H(\Omega^*)}\le\EL(u_n,u_n)+C_1\|u_n\|^2_{L^2}$, which is bounded. Hence $u_n^*\rightharpoonup u^*$ weakly in $H(\Omega^*)$ along a subsequence. Since the norm is weakly lower semicontinuous and $T$ is continuous in $L^2$ (Lemma~\ref{Lz11}),
\begin{align*}
\EL(u^*,u^*)\le\liminf_{n\to\infty}\EL(u_n^*,u_n^*)\le\lim_{n\to\infty}\EL(u_n,u_n)=\EL(u,u).
\end{align*}
\end{proof}

\begin{proof}[Proof of Theorem~\ref{Tz1}\textit{(ii)}--\textit{(iii)}]
Let $u\in S(c)$. By part \textit{(i)}, $u^*\in H(\Omega^*)$. Since $u^*$ and $|u|$ are equimeasurable, $\|u^*\|_{L^2}^2=c$ and $\int(u^*)^2\ln u^*\,dx=\int u^2\ln|u|\,dx$. Hence $E(u^*)\le E(u)$, and $m_{\Omega^*}(c)\le m_\Omega(c)$. The inequality for the multipliers follows from $\lambda(c)=\frac{2m(c)}c-\frac\sigma2$, see \eqref{eq:z27}. If $\Omega$ is a ball, we may assume that it is centered at the origin, so that $\Omega^*=\Omega$. Let $u$ be a normalized ground state. Then $E(u^*)\le E(u)=m(c)$, so $u^*$ is a normalized ground state (Proposition~\ref{Pz10}), and it is radially symmetric and nonincreasing in $|x|$. By the definition of the symmetrization \cite[Section~3.3]{LL}, the set $\{u^*>0\}$ is an open ball $B_r$ centred at the origin with $|B_r|=|\{u\neq0\}|$. If $B_r\neq\Omega$, then $u^*=0$ in the nonempty open set $\Omega\setminus\overline{B_r}$, which contradicts Lemma~\ref{Lz12}, since $u^*\ge0$ is a normalized solution. Hence $|\{u\neq0\}|=|\Omega|$, and by Proposition~\ref{Pz1}\textit{(iv)}, either $u>0$ a.e.\ in $\Omega$ or $u<0$ a.e.\ in $\Omega$.
\end{proof}
\subsection{\texorpdfstring{The case $\sigma\ge\frac4N$}{The case sigma >= 4/N}}\label{sec:crit}
In this subsection we prove Theorem~\ref{Tz2}. With the convention of Section~\ref{sec:prelim}, if $D_1\subset D_2$, then $H(D_1)\subset H(D_2)$ with the same norm and the same energy, and $m_{D_2}(c)\le m_{D_1}(c)$. In the same way, for $u\in C_c^\infty(\R^N)$ the energy $E(u)$ computed in a ball containing $\operatorname{supp}u$ does not depend on the ball.

The next lemma is the computation behind the mass-critical exponent.

\begin{lemma}\label{Lz13}
Let $\sigma>0$, $u\in C_c^\infty(\R^N)$, $x_0\in\R^N$ and $\mu>0$, and set $u_\mu(x):=\mu^{N/2}u(\mu(x-x_0))$. Then $\|u_\mu\|_{L^2}=\|u\|_{L^2}$ and
\begin{equation}\label{eq:z45}
E(u_\mu)=E(u)+\theta(\ln\mu)\|u\|_{L^2}^2,\qquad \theta=1-\frac{\sigma N}4 .
\end{equation}
\end{lemma}

\begin{proof}
For functions in $C_c^\infty(\R^N)$ we have $\EL(v,v)=\cE(v)$ by \cite[Theorem 1.1]{CW} (see also \cite[(2.10)]{HSS}). Since $\widehat{u_\mu}(\xi)=\mu^{-N/2}e^{-ix_0\cdot\xi}\,\widehat u(\xi/\mu)$, the substitution $\xi=\mu\eta$ gives
\begin{align*}
\cE(u_\mu)=\int_{\R^N}2\ln(\mu|\eta|)\,|\widehat u(\eta)|^2\,d\eta=\cE(u)+2(\ln\mu)\|u\|_{L^2}^2 .
\end{align*}
A change of variables gives $\|u_\mu\|_{L^2}=\|u\|_{L^2}$ and
\begin{align*}
\int_{\R^N}u_\mu^2\ln|u_\mu|\,dx=\int_{\R^N}u^2\ln|u|\,dx+\frac N2(\ln\mu)\|u\|_{L^2}^2 .
\end{align*}
Inserting these identities in \eqref{eq:z14} gives \eqref{eq:z45}.
\end{proof}
\begin{proof}[Proof of Theorem~\ref{Tz2}]
\textit{(i)} Let $\sigma>\frac4N$, so that $\theta<0$. Choose $x_0\in\Omega$ and $r>0$ with $B_r(x_0)\subset\Omega$, and $u\in C_c^\infty(B_1(0))$ with $\|u\|_{L^2}^2=c$. For $\mu\ge1/r$, the function $u_\mu$ of Lemma~\ref{Lz13} is supported in $B_{1/\mu}(x_0)\subset\Omega$, so $u_\mu\in S(c)$, and $E(u_\mu)=E(u)+\theta c\ln\mu\to-\infty$ as $\mu\to\infty$. Hence $\inf_{S(1)}E=-\infty$, and by \eqref{eq:z31}, which holds for every $\sigma>0$, $\ell_\sigma=0$. Since $E(v)=\frac\sigma4\|v\|_{L^2}^2>0$ for $v\in\mathcal N_0$, the level $\ell_\sigma$ is not attained, so \eqref{eq:z9} has no least-energy solution.

\noindent\textit{(ii)} Let $\sigma=\frac4N$, so that $\theta=0$. We first show that $m_\Omega(c)=m_{\R^N}(c)$. If $u\in C_c^\infty(\R^N)$ and $\|u\|_{L^2}^2=c$, then, with $x_0$ and $r$ as above, $u_\mu\in S(c)$ for $\mu$ large, and $E(u_\mu)=E(u)$ by \eqref{eq:z45}. Hence $m_\Omega(c)\le m_{\R^N}(c)$. 

Conversely, $C_c^\infty(\Omega)$ is dense in $\HO$ (Proposition~\ref{Pz2}\textit{(iii)}), and $E$ and the map $u\mapsto\sqrt c\,u/\|u\|_{L^2}$ are continuous on $\HO\setminus\{0\}$ (Proposition~\ref{Pz6}). Hence $m_\Omega(c)$ is the infimum of $E$ over $S(c)\cap C_c^\infty(\Omega)$, which is at least $m_{\R^N}(c)$. Next, \eqref{eq:z34} holds for every $\sigma>0$ (Proposition~\ref{Pz9}). In the critical case $\sigma=\frac4N$, it reduces to
\[
E(u)\ge\frac cN\left(1-\ln\frac c{c_\sharp}\right),
\qquad u\in S(c),
\]
in any bounded Lipschitz domain. Applied in a ball containing the support of $u\in C_c^\infty(\R^N)$, it gives the lower bound for $m_{\R^N}(c)$.

For the upper bound, for $f\in L^2(\R^N)\setminus\{0\}$ such that $\cE(f)$ converges absolutely and $f^2\ln|f|\in L^1(\R^N)$, we set
\begin{align*}
\mathcal D(f):=\cE(f)+\frac4N\ln\big(\|f\|_{L^2}\big)\|f\|_{L^2}^2+a_N\|f\|_{L^2}^2-\frac4N\int_{\R^N}f^2\ln|f|\,dx.
\end{align*}
Then $\mathcal D(tf)=t^2\mathcal D(f)$ for $t>0$. Since $\EL(u,u)=\cE(u)$ for $u\in C_c^\infty(\R^N)$, a direct computation from \eqref{eq:z14} with $\sigma=\frac4N$ yields
\begin{equation}\label{eq:z46}
E(u)=\frac cN\Big(1-\ln\frac c{c_\sharp}\Big)+\frac12\mathcal D(u)\qquad\text{for }u\in C_c^\infty(\R^N),\ \|u\|_{L^2}^2=c .
\end{equation}
Let $U(x):=(1+|x|^2)^{-N/2}$. The pointwise estimates
\[
U(x)\le\min\{1,|x|^{-N}\}
\quad\text{and}\quad
|\nabla U(x)|\le N(1+|x|^2)^{-(N+1)/2}
\]
imply that $U\in L^{4/3}(\R^N)\cap H^1(\R^N)$. By the Hausdorff--Young inequality, $\widehat U\in L^4(\R^N)$, and since $\ln|\xi|\in L^2(B_1(0))$ and $0\le2\ln|\xi|\le|\xi|^2$ for $|\xi|\ge1$, the integral $\cE(U)$ converges absolutely. Moreover $|t^2\ln t|\le\frac2et^{3/2}$ for $0<t\le1$ by Lemma~\ref{Lz2}, and $U^{3/2}\in L^1(\R^N)$, so $U^2\ln U\in L^1(\R^N)$.

We show that $\mathcal D(U)=0$. For $\alpha>\frac N2$ we have $\int_{\R^N}(1+|x|^2)^{-\alpha}dx=\pi^{N/2}\Gamma(\alpha-\frac N2)/\Gamma(\alpha)$. Taking $\alpha=N$, and differentiating in $\alpha$ at $\alpha=N$, we get
\begin{align*}
\|U\|_{L^2}^2=\frac{\pi^{N/2}\Gamma(\frac N2)}{\Gamma(N)},\qquad \int_{\R^N}U^2\ln U\,dx=-\frac N2\Big(\psi(N)-\psi\big(\tfrac N2\big)\Big)\|U\|_{L^2}^2.
\end{align*}
Next, by the integral representation of the Gamma function,
\[
U(x)=\frac{1}{\Gamma(N/2)}
\int_0^\infty t^{N/2-1}e^{-t(1+|x|^2)}\,dt,
\]
and the Fourier transform of $e^{-t|x|^2}$ is
$(2t)^{-N/2}e^{-|\xi|^2/(4t)}$. All integrands are positive, so Fubini's theorem applies to the truncated integrals $\int_\varepsilon^{1/\varepsilon}$, which converge to $U$ in $L^2(\R^N)$. Consequently, we obtain
\begin{align*}
\widehat U(\xi)=\frac{2^{-N/2}}{\Gamma(\frac N2)}\int_0^\infty \frac{e^{-t-|\xi|^2/(4t)}}t\,dt,\qquad |\widehat U(\xi)|^2=\frac{2^{-N}}{\Gamma(\frac N2)^2}\int_0^\infty\!\!\int_0^\infty\frac{e^{-t-\tau-a|\xi|^2}}{t\tau}\,dt\,d\tau,\quad a:=\frac{t+\tau}{4t\tau}.
\end{align*}
Differentiating $\int_{\R^N}|\xi|^{2s}e^{-a|\xi|^2}d\xi=\pi^{N/2}\Gamma(\frac N2+s)\Gamma(\frac N2)^{-1}a^{-N/2-s}$ at $s=0$ gives
\[
\int_{\R^N}2\ln|\xi|\,e^{-a|\xi|^2}d\xi=\pi^{N/2}a^{-N/2}\big(\psi(\frac N2)-\ln a\big).
\]
We substitute $t=rw$ and $\tau=r(1-w)$, so that $a^{-1}=4rw(1-w)$ and $dt\,d\tau=r\,dr\,dw$. The resulting integral converges absolutely, so Fubini's theorem yields
\begin{align*}
\cE(U)=\frac{\pi^{N/2}}{\Gamma(\frac N2)^2}\int_0^\infty\!\!\int_0^1r^{\frac N2-1}e^{-r}\big(w(1-w)\big)^{\frac N2-1}\Big(\psi\big(\tfrac N2\big)+\ln4+\ln r+\ln w+\ln(1-w)\Big)\,dw\,dr .
\end{align*}
We use $\int_0^\infty r^{\frac N2-1}e^{-r}dr=\Gamma(\frac N2)$, $\int_0^\infty r^{\frac N2-1}e^{-r}\ln r\,dr=\Gamma(\frac N2)\psi(\frac N2)$, $\int_0^1(w(1-w))^{\frac N2-1}dw=\frac{\Gamma(N/2)^2}{\Gamma(N)}$, and $\int_0^1(w(1-w))^{\frac N2-1}\ln w\,dw=\frac{\Gamma(N/2)^2}{\Gamma(N)}\big(\psi(\frac N2)-\psi(N)\big)$, and the same for $\ln(1-w)$ by symmetry. Using these identities, we deduce
\begin{align*}
\cE(U)=\Big(2\ln2+4\psi\big(\tfrac N2\big)-2\psi(N)\Big)\|U\|_{L^2}^2 .
\end{align*}
By \eqref{eq:z18}, $\frac2N\ln\|U\|_{L^2}^2+a_N=-2\ln2-2\psi(\frac N2)$. Adding up, we obtain
\begin{equation}\label{eq:z47}
\mathcal D(U)=\Big(2\ln2+4\psi\big(\tfrac N2\big)-2\psi(N)\Big)\|U\|_{L^2}^2-\Big(2\ln2+2\psi\big(\tfrac N2\big)\Big)\|U\|_{L^2}^2+2\Big(\psi(N)-\psi\big(\tfrac N2\big)\Big)\|U\|_{L^2}^2=0 .
\end{equation}
Now let $\chi\in C_c^\infty(\R^N)$ satisfy $0\le\chi\le1$ and $\chi=1$ on $B_1(0)$, and let $U_R:=\chi(\cdot/R)\,U\in C_c^\infty(\R^N)$. As $R\to\infty$, $U_R\to U$ in $L^{4/3}(\R^N)$ and in $H^1(\R^N)$, so $\widehat{U_R}\to\widehat U$ in $L^4(\R^N)$. Since $\ln|\xi|\in L^2(B_1(0))$ and $0\le2\ln|\xi|\le|\xi|^2$ for $|\xi|\ge1$, we get $\cE(U_R)\to\cE(U)$. Moreover, as $0\le U_R\le U\le1$, Lemma~\ref{Lz2} gives
\[
U_R^2|\ln U_R|\le\frac2eU^{3/2}\in L^1(\R^N).
\]
Hence, by the dominated convergence theorem, $\int U_R^2\ln U_R\,dx\to\int U^2\ln U\,dx$. Thus $\mathcal D(U_R)\to\mathcal D(U)=0$ and $\|U_R\|_{L^2}\to\|U\|_{L^2}$. By the homogeneity of $\mathcal D$, for every $\varepsilon>0$ there is $u\in C_c^\infty(\R^N)$ with $\|u\|_{L^2}^2=c$ and $\mathcal D(u)\le\varepsilon$, and \eqref{eq:z46} yields $m_{\R^N}(c)\le\frac cN\big(1-\ln\frac c{c_\sharp}\big)$. By \eqref{eq:z47}, the logarithmic Sobolev inequality becomes an equality for $U$, in agreement with \cite[Theorem~3]{Bec}.

Suppose now that $u\in S(c)$ satisfies $E(u)=m_\Omega(c)$. The proof of \eqref{eq:z43} does not use the value of $\sigma$, so $E(|u|)\le E(u)$, and $w:=|u|$ is also a minimizer. Let $B$ be an open ball with $\overline\Omega\subset B$. Then $w\in H(B)$, and by the first part, applied in $B$, $E(w)=m_\Omega(c)=m_{\R^N}(c)=m_B(c)$. Thus $w$ minimizes $E$ on $S(c)$ in $B$. Since Proposition~\ref{Pz10} holds for every $\sigma>0$ and relies only on the fact that
$E\in C^1(H(B),\mathbb R)$, its application to $B$ ensures the existence of $\lambda\in\mathbb R$ such that
\begin{align*}
\EL(w,\phi)=\sigma\int_B w\ln w\,\phi\,dx+\lambda\int_B w\phi\,dx\qquad\text{for all }\phi\in H(B).
\end{align*}
Choose $\phi\in C_c^\infty(B\setminus\overline\Omega)$ with $\phi\ge0$ and $\phi\neq0$. The right-hand side vanishes, since $w=0$ a.e.\ outside $\Omega$. By Lemma~\ref{Lz12} with $D=B$ and $V=B\setminus\overline\Omega$, the left-hand side is negative. This contradiction shows that $m_\Omega(c)$ is not attained. Let $(u_n)\subset S(c)$ be a minimizing sequence for $m(c)$. If a subsequence were bounded in $\HO$, then the derivation of \eqref{eq:z38} in the proof of Proposition~\ref{Pz1}\textit{(ii)}, which uses only the boundedness of $(u_n)$ in $\HO$, would apply with $\theta=0$ and would give $u\in S(c)$ with $E(u)\le m(c)$; this is impossible. Hence $\|u_n\|_{\HO}\to\infty$, and $\EL(u_n,u_n)\to\infty$ by Lemma~\ref{Lz11}. Combining $E(u_n)\to m(c)$ with the identity
\[
\int_\Omega u_n^2\ln|u_n|\,dx
=\frac{N}{4}\mathcal E_L(u_n,u_n)
+\frac{c}{2}-\frac{N}{2}E(u_n),
\]
we deduce that $\int_\Omega u_n^2\ln|u_n|\,dx\to\infty$.
Finally, $m(1)>-\infty$, so by Proposition~\ref{Pz8}\textit{(iii)} a minimizer of $E$ on $\mathcal N_0$ would give a minimizer of $E$ on $S(1)$. Hence \eqref{eq:z9} has no least-energy solution.
\end{proof}

\section{\texorpdfstring{Multiplicity of Normalized Solutions}{Multiplicity of Normalized Solutions}}\label{sec:F}

Throughout this section, $0<\sigma<\frac4N$ and $c>0$. Let $G(u):=\|u\|_{L^2}^2$. Since $G'(u)u=2c\neq0$ on $S(c)=G^{-1}(c)$, the sphere $S(c)$ is a closed symmetric $C^1$-submanifold of $\HO$ that does not contain $0$.

For a closed set $A\subset H(\Omega)\setminus\{0\}$ with $A=-A$, the Krasnoselskii genus $\gamma(A)$ is the least $m\in\mathbb N$ for which there exists an odd continuous map
$A\to\mathbb R^m\setminus\{0\}$. If no such map exists, we set $\gamma(A)=\infty$, and by convention, $\gamma(\emptyset)=0$. We use two standard properties \cite[Chapter~7]{Rab}. If there exists an odd continuous map from $A$ to $B$, then
$\gamma(A)\leq\gamma(B)$. Moreover, $\gamma(A)=k$ if $A$ is odd-homeomorphic to the unit sphere $S^{k-1}\subset\mathbb R^k$.

To detect critical points, we use the Ljusternik--Schnirelmann theorem of Szulkin for even functionals on symmetric $C^1$-manifolds.

\begin{proposition}[{\cite[Corollary~4.1]{Szu}}]\label{Pz12}
Let $M$ be a closed symmetric $C^1$-submanifold of a real Banach space with $0\notin M$, and let $J\in C^1(M,\R)$ be even and bounded below. For $k\in\N$ let
\begin{align*}
\Sigma_k:=\{A\subset M:\ A\ \text{compact},\ A=-A,\ \gamma(A)\ge k\},\qquad c_k:=\inf_{A\in\Sigma_k}\,\sup_{u\in A}J(u).
\end{align*}
If $\Sigma_k\neq\emptyset$ and $J$ satisfies the Palais--Smale condition on $M$, then $J$ has at least $k$ distinct pairs $\pm u$ of critical points, and $c_1\le\dots\le c_k$ are critical values of $J$.
\end{proposition}
The statement on the levels $c_j$ is contained in the proof of \cite[Corollary~4.1]{Szu}. We apply Proposition~\ref{Pz12} with $M=S(c)$ and $J=E|_{S(c)}$, which is even, of class $C^1$ (Proposition~\ref{Pz6}) and bounded below (Proposition~\ref{Pz9}); the Palais--Smale condition is Proposition~\ref{Pz13} below.

We now show that each class $\Sigma_k$ contains a set on which $E$ is bounded.
\begin{lemma}\label{Lz14}
Let $e_1,e_2,\dots$ be the eigenfunctions of Proposition~\ref{Pz2}\textit{(iv)}, and for $k\in\N$ let $A_k:=\big\{\sqrt c\sum_{i=1}^kt_ie_i:\ \sum_{i=1}^kt_i^2=1\big\}$. Then $A_k\subset S(c)$ is compact and symmetric, $\gamma(A_k)=k$, and
\begin{equation}\label{eq:z81}
\sup_{u\in A_k}E(u)\le\frac c2\,\lambda_k^L(\Omega)+\frac{\sigma|\Omega|}{4e}+\frac{\sigma c}4 .
\end{equation}
Consequently, $\Sigma_k\neq\emptyset$, and the level
\begin{equation}\label{eq:z48}
c_k(c) := \inf_{A\in\Sigma_k} \sup_{u\in A} E(u)
\end{equation}
satisfies $-\infty < m(c) \le c_k(c) < \infty$.
\end{lemma}

\begin{proof}
The map $(t_1,\dots,t_k)\mapsto\sqrt c\sum_{i=1}^kt_ie_i$ is an odd homeomorphism from $S^{k-1}$ onto $A_k$. Hence $A_k$ is compact and $\gamma(A_k)=k$, and $A_k\subset S(c)$ since the $e_i$ are $L^2$-orthonormal. For $u\in A_k$ we have
\[
\EL(u,u)=c\sum_{i=1}^kt_i^2\lambda_i^L(\Omega)\le c\lambda_k^L(\Omega),
\]
and by Lemma~\ref{Lz2}, $-\int_\Omega u^2\ln|u|\,dx\le\int_{\{|u|\le1\}}u^2|\ln|u||\,dx\le\frac{|\Omega|}{2e}$. This gives \eqref{eq:z81}. Finally, $c_k(c)\ge m(c)>-\infty$ by Proposition~\ref{Pz9}.
\end{proof}
\medskip
\noindent\textit{The Palais--Smale condition on $S(c)$.} A sequence $(u_n)_{n\in\mathbb{N}}\subset S(c)$ is a Palais--Smale sequence for the constrained functional $E|_{S(c)}$ at energy level $d\in\mathbb{R}$ if $E(u_n)\to d$ and
\begin{equation}\label{eq:z49}
\Xi_n:=E'(u_n)-2\widetilde\lambda_n\,\langle u_n,\cdot\rangle_{L^2}\ \to\ 0
\ \text{ in }\HO^*,
\qquad
\widetilde\lambda_n:=\frac{E'(u_n)u_n}{2c},
\end{equation}
where $\langle u,\phi\rangle_{L^2} = \int_\Omega u\phi\,dx$.
Let $\mathcal T_n:=\{\phi\in\HO:\int_\Omega u_n\phi\,dx=0\}$ be the tangent space of $S(c)$ at $u_n$. Since $\Xi_n=E'(u_n)$ on $\mathcal T_n$, and $\phi-c^{-1}\big(\int_\Omega u_n\phi\,dx\big)u_n\in\mathcal T_n$ for every $\phi\in\HO$,
\begin{align*}
\big\|E'(u_n)|_{\mathcal T_n}\big\|\le\|\Xi_n\|_{\HO^*}\le\big(1+C_2c^{-1/2}\|u_n\|_{\HO}\big)\big\|E'(u_n)|_{\mathcal T_n}\big\|,
\end{align*}
where $C_2$ is the norm of the embedding $\HO\hookrightarrow L^2(\Omega)$. Palais--Smale sequences are bounded in $\HO$ by Proposition~\ref{Pz9}, so \eqref{eq:z49} is the Palais--Smale condition used in Proposition~\ref{Pz12}.

\begin{proposition}\label{Pz13}
Every Palais--Smale sequence for $E|_{S(c)}$ at any level $d\in\R$ admits a strongly convergent subsequence in $\HO$ to a critical point $u\in S(c)$ of $E|_{S(c)}$ with $E(u)=d$.
\end{proposition}
\begin{proof}
Let $(u_n)$ satisfy \eqref{eq:z49} with $E(u_n)\to d$.

\noi\emph{Step 1. Bounds.} By Proposition~\ref{Pz9}, $(u_n)$ is bounded in $\HO$. By Lemma~\ref{Lz11}, Proposition~\ref{Pz3} and Lemmas~\ref{Lz7} and \ref{Lz4}, $\EL(u_n,u_n)$ and $\int_\Omega u_n^2\ln|u_n|\,dx$ are bounded, and so is $2c\,\widetilde\lambda_n=\EL(u_n,u_n)-\sigma\int_\Omega u_n^2\ln|u_n|\,dx$. For a subsequence, $\widetilde\lambda_n\to\widetilde\lambda\in\R$, $u_n\rightharpoonup u$ in $\HO$, and, by Proposition~\ref{Pz2}\textit{(ii)}, $u_n\to u$ in $L^2(\Omega)$, in $L^1(\Omega)$ and a.e. In particular $u\in S(c)$. Let $v_n:=u_n-u$.

\noi\emph{Step 2. The limit equation.} Fix  $\phi\in C_c^\infty(\Omega)$. Then $\Xi_n(\phi)\to 0$. Weak convergence in $\HO$ together with the $L^2$-continuity of $T$ implies that $\EL(u_n,\phi)\to\EL(u,\phi)$. Moreover, $\int_\Omega u_n\phi\,dx \to \int_\Omega u\phi\,dx$ and $\widetilde\lambda_n\to\widetilde\lambda$.

For the nonlinear term,  $u_n\ln|u_n|\to u\ln|u|$  almost everywhere in $\Omega$.
By Lemma~\ref{Lz9}, the family
$\{u_n\ln|u_n|\}$ is uniformly integrable on $\Omega$, so the bounded multiplier $\phi$ ensures that $\{u_n\ln|u_n|\,\phi\}$ is  uniformly integrable. Vitali's convergence theorem then gives
\begin{align*}
\int_\Omega u_n\ln|u_n|\,\phi\,dx \to
\int_\Omega u\ln|u|\,\phi\,dx.
\end{align*}
Passing to the limit in $\Xi_n(\phi)\to0$, we obtain
\begin{equation}\label{eq:z52}
\EL(u,\phi) = \sigma\int_\Omega u\ln|u|\,\phi\,dx
+ 2\widetilde\lambda\int_\Omega u\phi\,dx, \qquad
\forall\,\phi\in C_c^\infty(\Omega).
\end{equation}
Both sides of \eqref{eq:z52} define continuous linear functionals on $\HO$ (Proposition~\ref{Pz6}). Since $C_c^\infty(\Omega)$ is dense in $\HO$ (Proposition~\ref{Pz2}\textit{(iii)}), identity \eqref{eq:z52} holds for every $\phi\in\HO$. In particular, testing with $\phi = u$ yields
\begin{equation}\label{eq:z53}
\EL(u,u) = \sigma\int_\Omega u^2\ln|u|\,dx
+ 2\widetilde\lambda c.
\end{equation}
\noi\emph{Step 3. Convergence of the mixed term.} Testing $\Xi_n$ with the fixed limit
$u\in\HO$ and using $\|\Xi_n\|_{\HO^*}\to0$, we have
\begin{align*}
\EL(u_n,u)-\sigma\int_\Omega u_n\ln|u_n|\,u\,dx-2\widetilde\lambda_n\int_\Omega u_nu\,dx\ \to\ 0 .
\end{align*}
Since $\EL(u_n,u)\to\EL(u,u)$ and $\int_\Omega u_nu\, dx \to c$, it follows from \eqref{eq:z53} that
\begin{equation}\label{eq:z54}
\lim_{n\to\infty}\sigma\int_\Omega u_n\ln|u_n|\,u\,dx=\EL(u,u)-2\widetilde\lambda c =\sigma\int_\Omega u^2\ln|u|\,dx .
\end{equation}
\noi\emph{Step 4. Strong convergence in $\HO$.} Testing $\Xi_n$ against $v_n=u_n-u$, which is bounded in $\HO$, and using $\Xi_n\to0$, we obtain
\begin{align*}
\EL(u_n,v_n)-\sigma\int_\Omega u_n\ln|u_n|\,v_n\,dx-2\widetilde\lambda_n\int_\Omega u_nv_n\,dx\to0 .
\end{align*}
As in \eqref{eq:z36}, we have
$\EL(u_n,v_n)=\|v_n\|_{\HO}^2+o(1)$, while by the strong convergence $u_n\to u$ in $L^2(\Omega)$, $\int_\Omega u_nv_n\, dx \to0$. Hence,
\begin{equation}\label{eq:z55}
\|v_n\|_{\HO}^2=\sigma\int_\Omega u_n\ln|u_n|\,v_n\,dx+o(1)
=\sigma\int_\Omega u_n^2\ln|u_n|\,dx-\sigma\int_\Omega u_n\ln|u_n|\,u\,dx+o(1).
\end{equation}
By Lemma~\ref{Lz6} and \eqref{eq:z54}, the right-hand side of \eqref{eq:z55} simplifies to
$\sigma\int_\Omega v_n^2\ln|v_n|\,dx+o(1)$. Applying the logarithmic Sobolev inequality \eqref{eq:z17} to $v_n$, using $\|v_n\|_{L^2}\to0$ and $\EL(v_n,v_n)=\|v_n\|^2_{\HO}+o(1)$, we deduce
\begin{align*}
\|v_n\|_{\HO}^2\ \le\ \frac{\sigma N}4\,\|v_n\|_{\HO}^2+o(1),
\qquad\text{i.e.,}\qquad \theta\,\|v_n\|_{\HO}^2\le o(1).
\end{align*}
Since $\theta>0$, $u_n\to u$ strongly in $\HO$. By continuity of $E$ and $E'$, $E(u)=d$ and $u$ is a critical point of $E|_{S(c)}$ with associated Lagrange
multiplier $\lambda=2\widetilde\lambda$.
\end{proof}

\medskip
\noindent\textit{Eigenvalue comparison and divergence of the critical levels.} We relate the minimax values $c_k(c)$ to the Dirichlet spectrum of $\Ldel$.

\begin{lemma}\label{Lz15}
Let $A\subset S(c)$ be compact and symmetric with $\gamma(A)\ge k$. Then
\[
\sup_{u\in A}\EL(u,u)\ge\lambda_k^L(\Omega)\,c.
\]
\end{lemma}
\begin{proof}
Let $e_1,\dots,e_{k-1}$ be as in Proposition~\ref{Pz2}\textit{(iv)}, and $h(u):=\big(\int_\Omega ue_1\,dx,\dots,\int_\Omega ue_{k-1}\,dx\big)$. Then $h:A\to\R^{k-1}$ is odd and continuous. Since $\gamma(A)\ge k$, the definition of the genus gives $\bar u\in A$ with $h(\bar u)=0$. By \eqref{eq:z16}, $\sup_{u\in A}\EL(u,u)\ge\EL(\bar u,\bar u)\ge\lambda_k^L(\Omega)\|\bar u\|_{L^2}^2=\lambda_k^L(\Omega)c$.
\end{proof}

\begin{proof}[Proof of Theorem \ref{Tz3}]
By Lemma~\ref{Lz14} and Propositions~\ref{Pz13} and \ref{Pz12}, each $c_k(c)$ is a critical value of $E|_{S(c)}$, and there are infinitely many pairs $\pm u$ of critical points. If $u$ is a critical point of $E|_{S(c)}$, then the constant sequence $u_n=u$ satisfies \eqref{eq:z49} with $\Xi_n=0$, by the two-sided bound before Proposition~\ref{Pz13}. Hence $u$ solves \eqref{eq:z4} with $\lambda=2\widetilde\lambda=E'(u)u/c$.

\emph{(i)} The map $\Theta u:=\sqrt c\,u$ is an odd homeomorphism of $\HO$ that maps $S(1)$ onto $S(c)$. Applying the monotonicity of the genus to $\Theta$ and $\Theta^{-1}$, we see that $A\mapsto\Theta(A)$ maps the class $\Sigma_k$ of $S(1)$ onto the class $\Sigma_k$ of $S(c)$. Since $E(\sqrt c\,u)=cE(u)-\frac\sigma4c\ln c$ for $u\in S(1)$ by \eqref{eq:z25}, we get $c_k(c)=c\,c_k(1)-\frac\sigma4c\ln c$.

\emph{(ii)} Let $A\in\Sigma_k$, and let $\bar u\in A$ be as in the proof of Lemma~\ref{Lz15}. By Proposition~\ref{Pz9}, we obtain
\[
\sup_{u\in A}E(u) \geq E(\bar u)
\geq \frac{\theta}{2}\EL(\bar u,\bar u)-K(c)\geq \frac{\theta}{2}\lambda_k^L(\Omega)c-K(c).
\]
Taking the infimum over $A$ gives the bound, and $c_k(c)\to\infty$ since $\lambda_k^L(\Omega)\to\infty$.

\emph{(iii)} By \eqref{eq:z27} and \textit{(i)}, every critical point at level $c_k(c)$ has the multiplier $\lambda=\frac{2c_k(c)}c-\frac\sigma2=2c_k(1)-\frac\sigma2(\ln c+1)$, which tends to $\infty$. Since $c_k(c)\to\infty$, infinitely many of the levels $c_k(c)$ are distinct.
\end{proof}

\begin{proof}[Proof of Corollary \ref{Cz1}]
By \cite[Corollary 1.4]{CVeig},
\begin{equation}\label{eq:z56}
\frac{\lambda_k^L(\Omega)}{\ln k}\rightarrow \frac{2}{N}
\qquad\text{as } k\to\infty.
\end{equation}
Theorem~\ref{Tz3}\textit{(ii)} and \eqref{eq:z56} give $\liminf_{k\to\infty}c_k(c)/\ln k\ge\theta c/N$. Since $c_k(c)\le\sup_{A_k}E$, \eqref{eq:z81} and \eqref{eq:z56} give $\limsup_{k\to\infty}c_k(c)/\ln k\le c/N$. The bounds for $\lambda_{(k)}(c)=2c_k(1)-\frac\sigma2(\ln c+1)$ follow by taking $c=1$.
\end{proof}

\begin{remark}\label{Rz2}
The limit $\frac2N$ in \eqref{eq:z56} agrees with Weyl's law for the symbol $2\ln|\xi|$: the number of eigenvalues below $\lambda$ behaves like $(2\pi)^{-N}|\Omega|\,|B_1|\,e^{N\lambda/2}$ as $\lambda\to\infty$; compare \cite[Remark~1.5]{CVeig}. We expect that $c_k(c)/\ln k\to\frac cN$. For a set spanned by $k$ functions concentrated in disjoint balls of radius of order $k^{-1/N}$, the gain in the logarithmic term due to the concentration is cancelled by the splitting of the mass among the $k$ balls, and the supremum of $E$ on the set is again $\frac cN\ln k+O(1)$. We have no proof.
\end{remark}

\begin{proof}[Proof of Corollary~\ref{Cz2}]
Let $c=1$. By Theorem~\ref{Tz3}, for every $k$ there is a normalized solution $(u_k,\lambda_{(k)}(1))$ with $u_k\in S(1)$, $E(u_k)=c_k(1)$ and $\lambda_{(k)}(1)=2c_k(1)-\frac\sigma2$. By Proposition~\ref{Pz8}\textit{(i)}, $v_k:=e^{\lambda_{(k)}(1)/\sigma}u_k$ solves \eqref{eq:z9}, and by \eqref{eq:z27} with $\lambda=0$, $E(v_k)=\frac\sigma4\|v_k\|_{L^2}^2=\frac\sigma4e^{2\lambda_{(k)}(1)/\sigma}$, which is the stated formula. Since $\ln E(v_k)=\ln\frac\sigma4-1+\frac4\sigma c_k(1)$, the bounds follow from Corollary~\ref{Cz1} with $c=1$. As $c_k(1)\to\infty$, infinitely many of the values $E(v_k)$ are distinct.
\end{proof}

\section{\texorpdfstring{Small-order limits and $L^\infty$ bounds}{Small-order limits and L-infinity bounds}}\label{sec:E}

Throughout this section, $c>0$ and $0<\sigma<\frac4N$, and $H^s_0(\Omega)$, $I_s$, $p(s)$, $\widetilde E_s$ and $\widetilde m_s(c)$ are as in Section~\ref{sec:prelim} and \eqref{eq:z10}. Since $I_s(u)\to\|u\|_{L^2}^2$ and $\frac1{p(s)}\int_\Omega|u|^{p(s)}\,dx\to\frac12\|u\|_{L^2}^2$ as $s\to0^+$, the factor $\frac1s$ in \eqref{eq:z10} extracts the first-order term. We first show that the sharp constant in the fractional Gagliardo--Nirenberg inequality with exponent $p(s)$ is $1+O(s)$.

\begin{lemma}\label{Lz16}
There exists $s_0=s_0(N,\sigma)>0$ such that for all $0<s<s_0$, one has $2<p(s)<2^*_s$ and for
every $u\in H^s(\R^N)$,
\begin{equation}\label{eq:z59}
\int_{\R^N}|u|^{p(s)}dx\ \le\ \mathcal S(N,s,\sigma)\,
\big(I_s(u)\big)^{1-\theta}\big(\|u\|_{L^2}^2\big)^{\frac{p(s)}2-1+\theta},
\end{equation}
where $\mathcal S(N,s,\sigma)$ is the best constant in \eqref{eq:z59}, that is, the supremum over $u\in H^s(\R^N)\setminus\{0\}$ of the left-hand side of \eqref{eq:z59} divided by $I_s(u)^{1-\theta}\|u\|_{L^2}^{p(s)-2+2\theta}$. It satisfies
\begin{align*}
\mathcal S(N,s,\sigma)\ \le\ \kappa_{N,s}^{\,1-\theta}\ =\ 1+(1-\theta)a_Ns+o(s),
\quad\text{and}\quad \mathcal S(N,s,\sigma)\to1\ \ \text{ as }s\to0^+.
\end{align*}
\end{lemma}
\begin{proof}
Since $2_s^*-2=\frac{4s}{N-2s}>\frac{4s}{N}>\sigma s=p(s)-2$, the inequality $2<p(s)<2_s^*$ holds for all sufficiently small $s>0$. To establish the upper bound for $\mathcal S(N,s,\sigma)$, we interpolate between $L^2$ and $L^{2^*_s}$,
\begin{align*}
\|u\|_{L^{p(s)}}
\leq
\|u\|_{L^{2_s^*}}^a
\|u\|_{L^2}^{1-a},
\end{align*}
where $a\in(0,1)$ is determined by $\frac1{p(s)}
= \frac{a}{2_s^*}+\frac{1-a}{2}$.
Using the relations
\begin{align*}
\frac1{2_s^*}-\frac12=-\frac{s}{N}, \qquad\text{and}\qquad \frac1{p(s)}-\frac12
=
-\frac{\sigma s}{2p(s)},
\end{align*}
we obtain $a=\frac{N\sigma}{2p(s)}$. Consequently,
\begin{align*}
\frac{ap(s)}2=\frac{N\sigma}{4}=1-\theta, \qquad\text{and}\qquad
\frac{(1-a)p(s)}2
= \frac{p(s)}2-1+\theta.
\end{align*}
In particular, the exponent $1-\theta=\frac{N\sigma}4$ does not depend on $s$. Raising the interpolation inequality to the power $p(s)$ yields
\begin{align*}
\int_{\mathbb{R}^N}|u|^{p(s)}\,dx
\leq
\|u\|_{L^{2_s^*}}^{ap(s)}
\|u\|_{L^2}^{(1-a)p(s)}.
\end{align*}
Applying the sharp fractional Sobolev inequality from
Proposition~\ref{Pz5}, we obtain
\begin{equation*}
\int_{\mathbb{R}^N}|u|^{p(s)}\,dx
\leq \bigl(\|u\|_{L^{2_s^*}}^2\bigr)^{1-\theta}
\bigl(\|u\|_{L^2}^2\bigr)^{\frac{p(s)}2-1+\theta}\\
\leq \kappa_{N,s}^{1-\theta}
I_s(u)^{1-\theta} \bigl(\|u\|_{L^2}^2\bigr)^{\frac{p(s)}2-1+\theta}.
\end{equation*}
Therefore, $\mathcal S(N,s,\sigma)\leq \kappa_{N,s}^{1-\theta}$, and \eqref{eq:z19} gives $\kappa_{N,s}^{1-\theta}=1+(1-\theta)a_Ns+o(s)$.
It remains to prove the corresponding lower bound. Fix
$u\in C_c^\infty(\mathbb{R}^N)$ such that $\|u\|_{L^2}=1$. Since $|\xi|^{2s}\to1$ as $s\to0^+$, we have $I_s(u)\rightarrow\|u\|_{L^2}^2=1$.
Moreover, since $p(s)\to2$, $\int_{\mathbb{R}^N}|u|^{p(s)}\,dx
\rightarrow \int_{\mathbb{R}^N}|u|^2\,dx=1$
by dominated convergence. Hence, the quotient appearing in the definition of $\mathcal S(N,s,\sigma)$, evaluated at this fixed function $u$, converges to $1$. Since $\mathcal S(N,s,\sigma)$ is the supremum of this quotient, we obtain $\liminf_{s\to0^+}\mathcal S(N,s,\sigma)\geq1$. This concludes the proof.
\end{proof}

The next lemma gives the existence of $u_s$ for fixed $s$.

\begin{lemma}\label{Lz17}
For $0<s<s_0$, the infimum $\widetilde m_s(c)$ is finite and achieved by some
$u_s\in H^s_0(\Omega)$, which solves
\begin{equation}\label{eq:z60}
\langle u_s,\phi\rangle_{ H^s}=\int|u_s|^{p(s)-2}u_s\,\phi\,dx
+\Lambda_s\int u_s\phi\,dx, \quad \forall \phi\in H^s_0(\Omega),
\qquad I_s(u_s)-\int|u_s|^{p(s)}=\Lambda_s\,c ,
\end{equation}
for some Lagrange multiplier $\Lambda_s\in\R$.
\end{lemma}

\begin{proof}
By Lemma~\ref{Lz16}, $s\widetilde E_s(u)\ge\frac12I_s(u)-\frac{\mathcal S(N,s,\sigma)}{p(s)}c^{\frac{p(s)}2-1+\theta}I_s(u)^{1-\theta}$ for $\|u\|_{L^2}^2=c$. Since $1-\theta<1$, $\widetilde m_s(c)$ is finite and minimizing sequences are bounded in $H^s_0(\Omega)$. Since $H^s_0(\Omega)$ embeds compactly into $L^q(\Omega)$ for $2\le q<2^*_s$ and $I_s$ is weakly lower semicontinuous, the weak limit of a minimizing sequence is a minimizer $u_s$ with $\|u_s\|_{L^2}^2=c$. The Lagrange multiplier rule gives \eqref{eq:z60}, and testing with $\phi=u_s$ gives the second identity.
\end{proof}
Since $|w|\in H^s_0(\Omega)$ and $I_s(|w|)\le I_s(w)$ for every $w\in H^s_0(\Omega)$ (by the argument used for $\zeta(u)$ in the proof of Lemma~\ref{Lz18} below), we have $\widetilde E_s(|u_s|)\le\widetilde E_s(u_s)$, so $|u_s|$ is also a minimizer. Hence the minimizers $u_s$ may be chosen nonnegative.

Each $u_s$ is bounded by a Moser iteration at fixed $s$; the proof needs no regularity of the boundary.

\begin{lemma}\label{Lz18}
Let $D\subset\R^N$ be a bounded open set, $0<s<\min\{1,\frac N2\}$, $q>\frac N{2s}$ and $a\in L^q(D)$. If $u\in H^s_0(D)$ satisfies $\langle u,\phi\rangle_{H^s}=\int_D a\,u\,\phi\,dx$ for all $\phi\in H^s_0(D)$, then $u\in L^\infty(D)$. In particular, $u_s\in L^\infty(\Omega)$ for every $0<s<s_0$.
\end{lemma}
\begin{proof}
Let $q'=\frac q{q-1}$. Since $q>\frac N{2s}$, we have $\chi:=\frac{2^*_s}{2q'}>1$. For $\beta\ge1$ and $L>0$ let
\begin{align*}
\zeta(t):=t\min\{|t|,L\}^{2(\beta-1)},\qquad Z(t):=t\min\{|t|,L\}^{\beta-1},\qquad t\in\R .
\end{align*}
Both functions are odd, nondecreasing and Lipschitz, $\zeta(0)=Z(0)=0$, and $(Z')^2\le\beta^2\zeta'$ a.e. By the Cauchy--Schwarz inequality,
\[
(Z(\tau_1)-Z(\tau_2))^2\le\beta^2(\tau_1-\tau_2)(\zeta(\tau_1)-\zeta(\tau_2))\quad \text{for all}~ \tau_1,\tau_2\in\R.
\]
Moreover $\zeta(u)\in H^s_0(D)$: if $u_n\in C_c^\infty(D)$ and $u_n\to u$ in $H^s(\R^N)$, then each $\zeta(u_n)$ is Lipschitz with compact support in $D$, hence in $H^s_0(D)$, and $\zeta(u_n)$ is bounded in $H^s(\R^N)$ and tends to $\zeta(u)$ in $L^2$, hence weakly in $H^s(\R^N)$. We test the equation with $\zeta(u)$ and use the Gagliardo form of $\langle\cdot,\cdot\rangle_{H^s}$ (see Proposition~\ref{Pz5}). Since $u\zeta(u)=Z(u)^2$, we get
\begin{align*}
I_s(Z(u))\le\beta^2\langle u,\zeta(u)\rangle_{H^s}=\beta^2\int_D a\,Z(u)^2\,dx\le\beta^2\|a\|_{L^q}\|Z(u)\|_{L^{2q'}}^2 .
\end{align*}
By the fractional Sobolev inequality of Proposition~\ref{Pz5} and $|Z(u)|\le|u|^\beta$, it follows that $\|Z(u)\|_{L^{2^*_s}}^2\le\kappa_{N,s}\beta^2\|a\|_{L^q}\|u\|_{L^{2q'\beta}}^{2\beta}$. If $u\in L^{2q'\beta}(D)$, letting $L\to\infty$ gives
\begin{align*}
\|u\|_{L^{2q'\beta\chi}}\le\big(\kappa_{N,s}\beta^2\|a\|_{L^q}\big)^{\frac1{2\beta}}\|u\|_{L^{2q'\beta}} .
\end{align*}
Since $2q'<2^*_s$, we have $u\in L^{2q'}(D)$. Taking $\beta=\chi^k$, $k=0,1,2,\dots$, and iterating, we obtain $\|u\|_{L^\infty}\le C\|u\|_{L^{2q'}}$ with $C=\prod_{k\ge0}(\kappa_{N,s}\chi^{2k}\|a\|_{L^q})^{1/(2\chi^k)}<\infty$.

For the last assertion, \eqref{eq:z60} has this form with $a=|u_s|^{\sigma s}+\Lambda_s$. Since $u_s\in L^{2^*_s}(\Omega)$, we have $a\in L^q(\Omega)$ with $q=\frac{2^*_s}{\sigma s}$, and $q>\frac N{2s}$ if and only if $\sigma(N-2s)<4$, which holds because $\sigma N<4$.
\end{proof}

A fixed test function gives an upper bound for the limit of the levels.

\begin{lemma}\label{Lz19}
$\limsup_{s\to0^+}\widetilde m_s(c)\le m(c)$.
\end{lemma}

\begin{proof}
Let $v\in C_c^\infty(\Omega)$ with $\|v\|_{L^2}^2=c$. By \eqref{eq:z10},
\begin{align*}
\widetilde E_s(v)=\frac{I_s(v)-c}{2s}+\frac{c\sigma}{2p(s)}-\frac1{p(s)}\int_\Omega v^2\,\frac{|v|^{\sigma s}-1}s\,dx .
\end{align*}
By Lemma~\ref{Lz1}\textit{(ii)}, the first term tends to $\frac12\EL(v,v)$, and the second tends to $\frac{\sigma c}4$. The integrand of the last term tends to $\sigma v^2\ln|v|$ a.e., and, since $|e^x-1|\le|x|e^{x^+}$, it is bounded for $0<s\le1$ by $\sigma v^2|\ln|v||\max\{1,\|v\|_{L^\infty}^\sigma\}\in L^1(\Omega)$. Hence $\widetilde E_s(v)\to E(v)$. Given $\varepsilon>0$, the density of $C_c^\infty(\Omega)$ in $\HO$ (Proposition~\ref{Pz2}\textit{(iii)}) and the continuity of $E$ and of $w\mapsto\sqrt c\,w/\|w\|_{L^2}$ on $\HO\setminus\{0\}$ give such a $v$ with $E(v)\le m(c)+\varepsilon$. Since $\widetilde m_s(c)\le\widetilde E_s(v)$, we get $\limsup_{s\to0^+}\widetilde m_s(c)\le m(c)+\varepsilon$.
\end{proof}

We bound the rescaled quadratic part of $\widetilde E_s(u_s)$ uniformly in $s$.

\begin{proposition}\label{Pz14}
There exist $s_1\in(0,s_0]$ and $C_4>0$, depending only on $N,\sigma,c,\Omega$, such that for all $0<s<s_1$,
\begin{align*}
\frac\theta4\cdot\frac{I_s(u_s)-c}{s}\ \le\ C_4 .
\end{align*}
Consequently $\sup_{0<s<s_1}\EL(u_s,u_s)<\infty$ and
$\sup_{0<s<{s_1}}\|u_s\|_{\HO}<\infty$.
\end{proposition}

\begin{proof}
By Lemma~\ref{Lz19}, there exists $A_1:=m(c)+1$ such that $\widetilde m_s(c)\le A_1$ for all sufficiently small $s>0$. Setting $I=I_s(u_s)$ and $\vartheta_s=\frac{\mathcal S(N,s,\sigma)}{p(s)}\,c^{\frac{p(s)}2-1+\theta}$, inequality \eqref{eq:z59} gives
\begin{align*}
sA_1\ \ge\ s\widetilde E_s(u_s)=\frac12I-\frac1{p(s)}\int|u_s|^{p(s)} \ge \frac12I-\vartheta_s\,I^{1-\theta}.
\end{align*}
Because $0<1-\theta<1$, the function $t\mapsto t^{1-\theta}$ is concave. Hence, for every $I\ge0$, its graph lies below the tangent line at $t=c$, giving $I^{1-\theta}\le c^{1-\theta}+(1-\theta)c^{-\theta}(I-c)$ for all $I\ge0$.
Therefore
\begin{equation}\label{eq:z63}
sA_1\ \ge\ \Big(\frac12-\vartheta_s(1-\theta)c^{-\theta}\Big)(I-c)
+\Big(\frac c2-\vartheta_s c^{1-\theta}\Big).
\end{equation}
As $s\to0^+$, Lemma~\ref{Lz16} ensures that
$\mathcal S(N,s,\sigma)\to1$ and $\mathcal S(N,s,\sigma)\le 1+(1-\theta)a_Ns+o(s)$. In addition, $\frac{1}{p(s)}=\frac12+O(s)$, and
\[
c^{\frac{p(s)}2-1+\theta} =c^{\theta+\frac{\sigma s}{2}} =c^{\theta}\bigl(1+O(s)\bigr).
\]
Therefore,
\begin{equation*}
\vartheta_s =\frac{\mathcal S(N,s,\sigma)}{p(s)}
c^{\frac{p(s)}2-1+\theta}
\le\left(\frac12+O(s)\right)
\left(1+O(s)\right)
c^{\theta}\bigl(1+O(s)\bigr)
\le\frac12c^{\theta}+Cs,
\end{equation*}
which implies
\begin{equation*}
\frac12-\vartheta_s(1-\theta)c^{-\theta} \ge\frac12-
\left(\frac12c^{\theta}+Cs\right)(1-\theta)c^{-\theta} =\frac{\theta}{2}-C(1-\theta)c^{-\theta}s.
\end{equation*}
Thus, for sufficiently small $s>0$, we have $\frac12-\vartheta_s(1-\theta)c^{-\theta} \ge\frac{\theta}{4}$. Similarly,
\begin{equation*}
\frac c2-\vartheta_sc^{1-\theta} \ge\frac c2-\left(\frac12c^{\theta}+Cs\right)c^{1-\theta}=-Cc^{1-\theta}s.
\end{equation*}
Consequently, there exists $C_3=C_3(N,\sigma,c)>0$ such that $\frac c2-\vartheta_sc^{1-\theta}\ge-C_3s$ for small $s>0$. Substituting these estimates into \eqref{eq:z63} gives
\begin{align*}
sA_1\ge\frac{\theta}{4}(I-c)-C_3s.
\end{align*}
If $I\ge c$, then $\frac\theta4(I-c)\le s{A_1}+C_3s$, so $\frac{\theta}{4}\frac{I-c}{s}\le {A_1}+C_3$. If $I<c$, the left-hand side is negative. Hence the claim holds with $C_4:=|{A_1}|+C_3+1>0$. Applying Lemmas~\ref{Lz1} and~\ref{Lz11}, we conclude
\begin{align*}
\mathcal E_L(u_s,u_s) \le\frac{I-c}{s}
\le\frac{4C_4}{\theta}, \qquad \text{ and } \qquad\|u_s\|_{\HO}^2\le\EL(u_s,u_s)+C_1c.
\end{align*}
which completes the proof.
\end{proof}

The proof of Theorem~\ref{Tz4}\textit{(i)} does not use part \textit{(ii)}.

\begin{proof}[Proof of Theorem~\ref{Tz4}\textit{(i)}]
By Lemma~\ref{Lz1}, Lemma~\ref{Lz11} and Proposition~\ref{Pz14}, for $0<s<s_1$,
\begin{equation}\label{eq:z64}
\|u_s\|_{\HO}^2-C_1c\le\EL(u_s,u_s)\le\frac{I_s(u_s)-c}s\le\frac{4C_4}\theta .
\end{equation}
Hence $(u_s)$ is bounded in $\HO$, $I_s(u_s)\to c$, and $\sup_s\varrho(u_s)<\infty$ by Proposition~\ref{Pz3} and Lemma~\ref{Lz7}. Given $s_n\to0^+$, by Proposition~\ref{Pz2}\textit{(ii)} a subsequence, still written $s$, satisfies $u_s\rightharpoonup u_0$ in $\HO$ and $u_s\to u_0$ in $L^2(\Omega)$ and a.e., so $\|u_0\|_{L^2}^2=c$.

First, $\int_\Omega|u_s|^{p(s)}dx\to c$. Indeed, $e^y\ge1+y$ with $y=\sigma s\ln|u_s|$ and Lemma~\ref{Lz2} give $\int_\Omega|u_s|^{p(s)}dx\ge c-\frac{\sigma s|\Omega|}{2e}$, while \eqref{eq:z59} gives $\int_\Omega|u_s|^{p(s)}dx\le \mathcal S(N,s,\sigma)I_s(u_s)^{1-\theta}c^{\frac{p(s)}2-1+\theta}\to c$ by Lemma~\ref{Lz16}.

Next, by the second identity in \eqref{eq:z60}, $I_s(u_s)=\int_\Omega|u_s|^{p(s)}dx+\Lambda_sc$, and therefore
\begin{equation}\label{eq:z65}
\widetilde m_s(c)=\widetilde E_s(u_s)=\frac{\Lambda_sc}{2s}+\frac{\sigma}{2p(s)}\int_\Omega|u_s|^{p(s)}\,dx .
\end{equation}
By Lemma~\ref{Lz19}, $\widetilde m_s(c)$ is bounded above. It is also bounded below. Indeed, the proof of Proposition~\ref{Pz14} shows that $s\widetilde E_s(u_s)\ge a_s(I-c)+b_s$ with $I=I_s(u_s)$, $a_s\in[\frac\theta4,\frac12]$ and $b_s\ge-C_3s$ for small $s$; since $I-c\ge-C_1cs$ by \eqref{eq:z64}, we get $\widetilde m_s(c)\ge-\frac12C_1c-C_3$. By \eqref{eq:z65}, $\Lambda_s/s$ is bounded. Passing to a further subsequence, $\Lambda_s/s\to\lambda_0\in\R$, and then $\widetilde m_s(c)\to\frac{\lambda_0c}2+\frac{\sigma c}4$.

Now fix $\phi\in C_c^\infty(\Omega)$. Testing \eqref{eq:z60} with $\phi$ and dividing by $s$, we get
\begin{align*}
\int_{\R^N}u_s\,\frac{(-\Delta)^s\phi-\phi}s\,dx=\int_\Omega\frac{|u_s|^{\sigma s}-1}s\,u_s\phi\,dx+\frac{\Lambda_s}s\int_\Omega u_s\phi\,dx .
\end{align*}
By \cite[Theorem 1.1]{CW}, $((-\Delta)^s\phi-\phi)/s\to\Ldel\phi$ in $L^2(\R^N)$, so the left-hand side tends to $\int u_0\Ldel\phi\,dx=\EL(u_0,\phi)$; the last identity holds for $u_0\in C_c^\infty(\Omega)$ by \cite[Theorem 1.1]{CW}, and for $u_0\in\HO$ by density. The integrand $g_s:=s^{-1}(|u_s|^{\sigma s}-1)u_s\phi$ tends to $\sigma u_0\ln|u_0|\,\phi$ a.e. We show that $(g_s)$ is uniformly integrable. Let $R\ge1$ and $\sigma s\le\frac12$. On $\{|u_s|\le1\}$, $|g_s|\le\sigma|u_s\ln|u_s||\,|\phi|\le\frac\sigma e\|\phi\|_{L^\infty}$, since $1-e^{-x}\le x$ for $x\ge0$. Since $e^x-1\le xe^x$ for $x\ge0$, on $\{1<|u_s|\le R\}$ we have $|g_s|\le\sigma R^{3/2}\ln R\,\|\phi\|_{L^\infty}$, and on $\{|u_s|>R\}$
\begin{align*}
|g_s|\le\sigma|u_s|^{1+\sigma s}\ln|u_s|\,|\phi|\le\sigma R^{\sigma s-1}\varphi(|u_s|)\,\|\phi\|_{L^\infty}\le\sigma R^{-1/2}\varphi(|u_s|)\,\|\phi\|_{L^\infty} .
\end{align*}
Since $\sup_s\varrho(u_s)<\infty$, the family $(g_s)$ is uniformly integrable on $\Omega$, and Vitali's theorem gives
\begin{align*}
\EL(u_0,\phi)=\sigma\int_\Omega u_0\ln|u_0|\,\phi\,dx+\lambda_0\int_\Omega u_0\phi\,dx\qquad\text{for all }\phi\in C_c^\infty(\Omega).
\end{align*}
Both sides are continuous in $\phi\in\HO$ by \eqref{eq:z24}, so by density the identity holds for all $\phi\in\HO$. Thus $(u_0,\lambda_0)$ is a normalized solution, and by \eqref{eq:z27} and Lemma~\ref{Lz19},
\begin{align*}
m(c)\le E(u_0)=\frac{\lambda_0c}2+\frac{\sigma c}4=\lim_{n\to\infty}\widetilde m_{s_n}(c)\le m(c).
\end{align*}
Hence $u_0$ is a normalized ground state, $\widetilde m_{s_n}(c)\to m(c)$, and $\lambda_0=\frac{2m(c)}c-\frac\sigma2=\lambda(c)$. The limits do not depend on the subsequence, so $\widetilde m_s(c)\to m(c)$ and $\Lambda_s/s\to\lambda(c)$ as $s\to0^+$. If $u_s\ge0$ for all $s$, then $u_0\ge0$, since $u_{s_n}\to u_0$ a.e.
\end{proof}

By \eqref{eq:z65}, which follows from \eqref{eq:z60} alone, $\frac{\Lambda_sc}{2s}\le\widetilde m_s(c)$, and by Lemma~\ref{Lz19}, $\widetilde m_s(c)\le m(c)+1$ for small $s$. Hence, after decreasing $s_1$ if necessary, and with $C_\Lambda:=\frac2c\big(|m(c)|+1\big)$,
\begin{equation}\label{eq:z66}
\Lambda_s\le C_\Lambda\,s\qquad\text{for all }0<s<s_1 .
\end{equation}
We first prove Theorem~\ref{Tz5}, where the argument is simplest. For $\delta>0$ let
\begin{align*}
\mathcal E_0^\delta(u,v):=\frac{c_N}2\iint_{\{|x-y|<\delta\}}\frac{(u(x)-u(y))(v(x)-v(y))}{|x-y|^N}\,dx\,dy,\qquad k_\delta(z):=c_N\mathbf 1_{\{|z|\ge\delta\}}|z|^{-N}.
\end{align*}
For $u,v\in\HO$ these integrals converge absolutely, and splitting the integrals in \eqref{eq:z13} at $|x-y|=\delta$ gives
\begin{equation}\label{eq:z69}
\EL(u,v)=\mathcal E_0^\delta(u,v)+(\rho_N-2\ln\delta)\int_\Omega uv\,dx-\int_\Omega(k_\delta*u)\,v\,dx .
\end{equation}
Indeed, if $\delta<1$, then the kernel is bounded on $\{\delta\le|x-y|<1\}$, so we may expand the product in the integrand of $\langle u,v\rangle_{\HO}$ there. The diagonal terms give $c_N\omega_{N-1}\ln\frac1\delta\int uv\,dx=-2\ln\delta\int uv\,dx$, since $c_N\omega_{N-1}=2$, and the mixed terms combine with $-T(u,v)$ to $-\int(k_\delta*u)v\,dx$. The case $\delta\ge1$ is analogous. Moreover, $\|k_\delta\|_{L^2(\R^N)}^2=c_N^2\omega_{N-1}\int_\delta^\infty r^{-N-1}\,dr=\frac{2c_N}N\delta^{-N}$.
Since $C_{N,s}=s\,c_N\tau(s)$ and $\kappa_{\delta,s}=1+(\rho_N-2\ln\delta)s+o(s)$, the identity \eqref{eq:z69} is the first-order term, as $s\to0^+$, of the identity \eqref{eq:z70} of \cite{FJW} below. For this reason, the proof of Theorem~\ref{Tz5} is the same as that of Theorem~\ref{Tz4}\textit{(ii)}.

\begin{proof}[Proof of Theorem~\ref{Tz5}]
Let $M:=\|u^+\|_{L^\infty(\Omega)}$; we may assume $M>0$. Choose $\delta>0$ with $2\ln\delta=-\sigma\ln M-\lambda+\rho_N-1$. For $t>0$ let $w:=(u-t)^+$ and $n:=(u-t)^-$. Then $w\in\HO$, since $|w(x)-w(y)|\le|u(x)-u(y)|$. Since $u-t=w-n$ and $wn=0$,
\begin{equation}\label{eq:z79}
(u(x)-u(y))(w(x)-w(y))=(w(x)-w(y))^2+n(x)w(y)+n(y)w(x)\ge(w(x)-w(y))^2 ,
\end{equation}
so $\mathcal E_0^\delta(w,w)\le\mathcal E_0^\delta(u,w)$. Testing \eqref{eq:z28} with $w$ and using \eqref{eq:z69}, we get
\begin{align*}
\mathcal E_0^\delta(w,w)\le\int_\Omega\big(\sigma\ln|u|+\lambda-\rho_N+2\ln\delta\big)\,uw\,dx+\int_\Omega(k_\delta*u)\,w\,dx .
\end{align*}
On $\{w>0\}$ we have $t<u\le M$, so the bracket is at most $\sigma\ln M+\lambda-\rho_N+2\ln\delta=-1$, and the first integral is at most $-t\int_\Omega w\,dx$. By the Cauchy--Schwarz inequality, $\|k_\delta*u\|_{L^\infty}\le\|k_\delta\|_{L^2}\sqrt c$. Hence
\begin{align*}
0\le\mathcal E_0^\delta(w,w)\le\big(\sqrt c\,\|k_\delta\|_{L^2}-t\big)\int_\Omega w\,dx .
\end{align*}
If $t>\sqrt c\,\|k_\delta\|_{L^2}$, then $w=0$, that is, $u\le t$ a.e. Therefore
\begin{align*}
M\le\sqrt c\,\|k_\delta\|_{L^2}=\Big(\frac{2c_Nc}N\Big)^{1/2}\delta^{-N/2}=\Big(\frac{2c_Nc}N\Big)^{1/2}M^{\frac{\sigma N}4}\exp\Big(\frac N4\big(\lambda-\rho_N+1\big)\Big).
\end{align*}
Since $1-\frac{\sigma N}4=\theta$, this is the claimed bound for $M$. The pair $(-u,\lambda)$ is also a normalized solution, so the same bound holds for $\|u^-\|_{L^\infty(\Omega)}$.
\end{proof}

\noi
\textit{Uniform $L^\infty$ bounds.} Theorem~\ref{Tz4}\textit{(ii)} is proved by the argument of Theorem~\ref{Tz5}, with \eqref{eq:z69} replaced by the identity \eqref{eq:z70} of \cite{FJW}. In \cite{FJW} the equation is linear and $\delta$ is fixed by the eigenvalue. Here the zero-order coefficient $|u_s|^{\sigma s}+\Lambda_s-\kappa_{\delta,s}$ depends on $u_s$, so $\delta$ is chosen in terms of $\|u_s\|_{L^\infty(\Omega)}$, which is finite by Lemma~\ref{Lz18}.

For $\delta>0$ and $u,v\in H^s(\R^N)$, \cite[Section 3]{FJW} established the identity
\begin{equation}\label{eq:z70}
\langle u,v\rangle_{ H^s}=\mathcal E_s^\delta(u,v)+\kappa_{\delta,s}\int_{\R^N}uv\,dx-\int_{\R^N}(k_{\delta,s}*u)\,v\,dx,
\end{equation}
where
\begin{align*}
\mathcal E_s^\delta(u,v)=\frac{C_{N,s}}2\iint_{\{|x-y|<\delta\}}\frac{(u(x)-u(y))(v(x)-v(y))}{|x-y|^{N+2s}}\,dx\,dy,\qquad k_{\delta,s}=C_{N,s}\mathbf 1_{\{|z|>\delta\}}|z|^{-N-2s},
\end{align*}
\begin{align*}
\kappa_{\delta,s}=\frac{C_{N,s}\,\omega_{N-1}}{2s}\,\delta^{-2s}=\tau(s)\,\delta^{-2s},\qquad \tau(s)=\frac{C_{N,s}}{s\,c_N}=1+\rho_Ns+o(s),
\end{align*}
with $C_{N,s}$ the normalizing constant of $(-\Delta)^s$ and $\tau(s)$ as in \cite[Lemma 2.1]{FJW}. Note that
\begin{align*}
\|k_{\delta,s}\|_{L^2(\R^N)}=C_{N,s}\omega_{N-1}^{1/2}\delta^{-N/2-2s}(N+4s)^{-1/2}.
\end{align*}
We are now ready to establish the uniform bound stated in the introduction; the constant $K_\infty$ obtained below satisfies $K_\infty\ge1$, and $s_2$ can be taken in $(0,s_1)$.

\begin{proof}[Proof of Theorem \ref{Tz4}\textit{(ii)}]
Fix $s\in(0,s_1)$ and set $M=\|u_s^+\|_{L^\infty(\Omega)}$, which is finite by Lemma~\ref{Lz18}. We may assume $M\ge1$, since otherwise there is nothing to prove for the positive part. Define $\bar C=C_\Lambda-\rho_N+2$ and choose the cut-off scale
$\delta=M^{-\sigma/2}e^{-\bar C/2},\text{ so that } \delta^{-2s}=M^{\sigma s}e^{\bar Cs}$. Using $M^{\sigma s}\ge1$ and \eqref{eq:z66}, we obtain
\begin{align*}
\kappa_{\delta,s}-\Lambda_s-M^{\sigma s}=M^{\sigma s}\big(\tau(s)e^{\bar Cs}-1\big)-\Lambda_s\
&\ge\ \big(\tau(s)e^{\bar Cs}-1\big)-C_\Lambda s\\
&\ge(\rho_N+\bar C)s+o(s)-C_\Lambda s=2s+o(s),
\end{align*}
where the $o(s)$ depends only on $N$ and $\bar C$, and is independent of $M$, because $\tau(s)=1+\rho_Ns+o(s)$ and $e^{\bar Cs}=1+\bar Cs+O(s^2)$. Therefore, there exists $s_2\in(0,s_1)$ independent of $M$ with
\begin{equation}\label{eq:z71}
G=M^{\sigma s}+\Lambda_s-\kappa_{\delta,s}\ \le\ -s,\qquad\text{for all }0<s<s_2.
\end{equation}
Next, for any $t>0$, let $w:=(u_s-t)^+\in H^s_0(\Omega)$. By \eqref{eq:z79} with $u_s$ in place of $u$, $\mathcal E_s^\delta(w,w)\le\mathcal E_s^\delta(u_s,w)$.  Testing \eqref{eq:z70} and \eqref{eq:z60} with $w$ gives
\begin{align*}
\mathcal E_s^\delta(w,w)\le\mathcal E_s^\delta(u_s,w)=\int_\Omega\big(|u_s|^{\sigma s}+\Lambda_s-\kappa_{\delta,s}\big)u_sw\,dx+\int_\Omega(k_{\delta,s}*u_s)\,w\,dx.
\end{align*}
On $\{w>0\}$, we have $0<t<u_s\le M$, so $|u_s|^{\sigma s}\le M^{\sigma s}$ and hence the first integrand is at most $Gu_sw\le Gtw$ by \eqref{eq:z71} and $u_s\ge t$. For the second, Young's convolution inequality and $\|u_s\|_{L^2}=\sqrt c$ give $\|k_{\delta,s}*u_s\|_{L^\infty}\le\|k_{\delta,s}\|_{L^2}\sqrt c$. Consequently
\begin{align*}
0\ \le\ \mathcal E_s^\delta(w,w)\ \le\ \Big(\|k_{\delta,s}\|_{L^2}\sqrt c-st\Big)\int_\Omega w\,dx .
\end{align*}
If $t>\frac{\sqrt c}{s}\|k_{\delta,s}\|_{L^2}$, 
then $\int_\Omega w\,dx=0$, so that $u_s\le t$ a.e. in $\Omega$. Letting $t$ decrease to that threshold and using $\delta^{-N/2}=M^{\sigma N/4}e^{\bar CN/4}$, $\delta^{-2s}=M^{\sigma s}e^{\bar Cs},$ we deduce
\begin{equation}\label{eq:z73}
M\ \le\ \frac{\sqrt c}{s}\,\|k_{\delta,s}\|_{L^2}=\frac{\sqrt c\,C_{N,s}\,\omega_{N-1}^{1/2}}{s\sqrt{N+4s}}\,\delta^{-N/2-2s}\ \le\ B\,M^{\frac{\sigma N}4+\sigma s}=B\,M^{1-\theta+\sigma s},
\end{equation}
where
\begin{align*}
B:=\sqrt c\,\omega_{N-1}^{1/2}\,e^{|\bar C|(N/4+1)}\,\sup_{0<s<s_2}\frac{C_{N,s}}{s\sqrt{N+4s}}<\infty
\end{align*}
is independent of $s$ and of $M$, by $C_{N,s}/s\to c_N$. Since $0<M<\infty$, dividing inequality \eqref{eq:z73} by $M^{1-\theta+\sigma s}$ yields $M^{\theta-\sigma s}\le B$. For $s<\theta/(2\sigma)$ this gives $M\le B^{2/\theta}$. Applying the identical reasoning to $-u_s$, which solves the same equation because $v\mapsto|v|^{p(s)-2}v$ is odd, bounds $\|u_s^-\|_{L^\infty(\Omega)}$ by the same quantity. Taking $K_\infty=\max\{1,B^{2/\theta}\}$ and reducing $s_2$ below $\theta/(2\sigma)$ completes the proof. The constants $s_2$ and $K_\infty$ depend only on $N$, $\sigma$, $c$ and $\Omega$, and not on the choice of the minimizers $u_s$.
\end{proof}

\begin{remark}\label{Rz1}
The bound $M\le BM^{1-\theta+\sigma s}$ gives a bound for $M$ only because $1-\theta<1$, that is, $\sigma<\frac4N$. The same exponent $1-\theta=\frac{\sigma N}4$ appears in \eqref{eq:z59} and in Theorem~\ref{Tz5}, and $B^{2/\theta}\to\infty$ as $\sigma\to\frac4N$.
\end{remark}

We now prove part \textit{(iii)} of Theorem~\ref{Tz4}.

\begin{proof}[Proof of Theorem~\ref{Tz4}\textit{(iii)}]
Let $s_n\to0^+$ be as in part \textit{(i)}; we write $s$ for $s_n$. By Proposition~\ref{Pz3}, Lemma~\ref{Lz7} and Proposition~\ref{Pz14}, $\sup_s\varrho(u_s)<\infty$, so Lemma~\ref{Lz4} and \eqref{eq:z35} give
\begin{equation}\label{eq:z74}
\sup_{0<s<s_1}\Big|\int_\Omega u_s^2\ln|u_s|\,dx\Big|<\infty .
\end{equation}
\noi\emph{Step 1. The Taylor remainder.} Let
\begin{equation}\label{eq:z67}
R_s:=\frac1s\int_\Omega\Big(|u_s|^{\sigma s}-1-\sigma s\ln|u_s|\Big)u_s^2\,dx .
\end{equation}
Since $|u_s|^{p(s)}=u_s^2e^y$ with $y=\sigma s\ln|u_s|$,
\begin{equation}\label{eq:z68}
\frac1s\Big(\int_\Omega|u_s|^{p(s)}dx-c\Big)=\sigma\int_\Omega u_s^2\ln|u_s|\,dx+R_s .
\end{equation}
Since $0\le e^y-1-y\le\frac{y^2}2e^{y^+}$, and $e^{y^+}\le K_\infty^{\sigma s_2}=:C_K$ for $0<s<s_2$ by part \textit{(ii)}, Lemma~\ref{Lz2} on $\{|u_s|\le1\}$ and $\ln|u_s|\le\ln K_\infty$ on $\{|u_s|>1\}$ give
\begin{align*}
0\le R_s\le\frac{\sigma^2s}2\,C_K\int_\Omega u_s^2(\ln|u_s|)^2dx\le\frac{\sigma^2s}2\,C_K\Big(\frac{|\Omega|}{e^2}+(\ln K_\infty)^2c\Big)=:C's .
\end{align*}
\noi\emph{Step 2. Energy comparison.} By \eqref{eq:z10} and \eqref{eq:z68},
\begin{equation}\label{eq:z75}
\widetilde E_s(u_s)=\frac{I_s(u_s)-c}{2s}+\frac{c\sigma}{2p(s)}
-\frac{\sigma}{p(s)}\int_\Omega u_s^2\ln|u_s|\,dx-\frac{R_s}{p(s)} .
\end{equation}
By Lemma~\ref{Lz1}, $\frac{I_s(u_s)-c}{2s}\ge\frac12\EL(u_s,u_s)$. Since $\frac1{p(s)}=\frac12+O(s)$, \eqref{eq:z74} and $0\le R_s\le C's$ give $\widetilde E_s(u_s)\ge E(u_s)-C''s$. Hence $m(c)\le E(u_s)\le\widetilde m_s(c)+C''s$, and Lemma~\ref{Lz19} gives
\begin{equation}\label{eq:z76}
\widetilde m_s(c)\rightarrow m(c), \qquad
E(u_s)\rightarrow m(c).
\end{equation}
\noi\emph{Step 3. Compactness.} By \eqref{eq:z76}, $(u_s)$ is a minimizing sequence for $m(c)$. By Proposition~\ref{Pz1}\textit{(ii)}, every subsequence has a further subsequence that converges strongly in $\HO$, and the limit is $u_0$, since $u_s\to u_0$ in $L^2(\Omega)$. Hence $u_{s_n}\to u_0$ in $\HO$. Finally, $\|u_0\|_{L^\infty(\Omega)}\le K_\infty$, since $u_0$ is the a.e.\ limit of the $u_s$.
\end{proof}
\medskip
	      	  \noindent \textbf{Funding} \\
              The second author gratefully acknowledge the financial support provided by the Anusandhan National Research Foundation (ANRF), India, under the project sanction number\\ ANRF/ARGM/2025/002376/MTR.
              
              \medskip
	  \noindent \textbf{Competing Interests} \\
The author declares that there is no conflict of interest. 

\bibliographystyle{siam}
\bibliography{ref}

@misc{AGV,
	author        = {Arora, Rakesh and Giacomoni, Jacques and Vaishnavi, Arshi},
	title         = {The {B}rezis--{N}irenberg and logistic problem for the logarithmic {L}aplacian},
	year          = {2025},
	eprint        = {2504.18907},
	archivePrefix = {arXiv},
	primaryClass  = {math.AP},
	note          = {arXiv:2504.18907v3}
}

@article{AM,
	author  = {Arora, Rakesh and Mukherjee, Tuhina},
	title   = {On the {F}u{\v{c}}{\'\i}k spectrum of the logarithmic {L}aplacian},
	journal = {Calc. Var. Partial Differential Equations},
	volume  = {65},
	year    = {2026},
	pages   = {Paper No. 126},
	doi     = {10.1007/s00526-026-03302-8}
}

@article{Ard,
	author  = {Ardila, Alex H.},
	title   = {Orbital stability of {G}ausson solutions to logarithmic {S}chr{\"o}dinger equations},
	journal = {Electron. J. Differential Equations},
	volume  = {2016},
	year    = {2016},
	number  = {335},
	pages   = {1--9}
}

@article{BBM,
	author  = {Bia{\l}ynicki-Birula, Iwo and Mycielski, Jerzy},
	title   = {Nonlinear wave mechanics},
	journal = {Ann. Physics},
	volume  = {100},
	number  = {1-2},
	year    = {1976},
	pages   = {62--93}
}

@article{Bec,
	author  = {Beckner, William},
	title   = {Pitt's inequality and the uncertainty principle},
	journal = {Proc. Amer. Math. Soc.},
	volume  = {123},
	number  = {6},
	year    = {1995},
	pages   = {1897--1905}
}

@article{BL,
	author  = {Brezis, Ha{\"\i}m and Lieb, Elliott},
	title   = {A relation between pointwise convergence of functions and convergence of functionals},
	journal = {Proc. Amer. Math. Soc.},
	volume  = {88},
	number  = {3},
	year    = {1983},
	pages   = {486--490}
}

@article{CD,
	author  = {Carles, R{\'e}mi and Dong, Fangyuan},
	title   = {On the {C}auchy problem for logarithmic fractional {S}chr{\"o}dinger equation},
	journal = {Port. Math.},
	volume  = {82},
	year    = {2025},
	pages   = {155--175},
	doi     = {10.4171/PM/2133}
}

@article{Caz83,
	author  = {Cazenave, Thierry},
	title   = {Stable solutions of the logarithmic {S}chr{\"o}dinger equation},
	journal = {Nonlinear Anal.},
	volume  = {7},
	number  = {10},
	year    = {1983},
	pages   = {1127--1140}
}

@article{CL,
	author  = {Cazenave, Thierry and Lions, Pierre-Louis},
	title   = {Orbital stability of standing waves for some nonlinear {S}chr{\"o}dinger equations},
	journal = {Comm. Math. Phys.},
	volume  = {85},
	number  = {4},
	year    = {1982},
	pages   = {549--561}
}

@article{CCH,
	author  = {Chen, Huyuan and Chen, Rui and Hua, Bobo},
	title   = {Existence and convergence of least-energy solutions involving the logarithmic {S}chr{\"o}dinger operator},
	journal = {J. Differential Equations},
	volume  = {463},
	year    = {2026},
	pages   = {Paper No. 114171}
}

@article{CV,
	author  = {Chen, Huyuan and V{\'e}ron, Laurent},
	title   = {The {C}auchy problem associated to the logarithmic {L}aplacian with an application to the fundamental solution},
	journal = {J. Funct. Anal.},
	volume  = {287},
	number  = {3},
	year    = {2024},
	pages   = {Paper No. 110470}
}

@article{CVeig,
	author  = {Chen, Huyuan and V{\'e}ron, Laurent},
	title   = {Bounds for eigenvalues of the {D}irichlet problem for the logarithmic {L}aplacian},
	journal = {Adv. Calc. Var.},
	volume  = {16},
	number  = {3},
	year    = {2023},
	pages   = {541--558},
	doi     = {10.1515/acv-2021-0025}
}

@article{CW,
	author  = {Chen, Huyuan and Weth, Tobias},
	title   = {The {D}irichlet problem for the logarithmic {L}aplacian},
	journal = {Comm. Partial Differential Equations},
	volume  = {44},
	number  = {11},
	year    = {2019},
	pages   = {1100--1139}
}

@article{dAMS,
	author  = {d'Avenia, Pietro and Montefusco, Eugenio and Squassina, Marco},
	title   = {On the logarithmic {S}chr{\"o}dinger equation},
	journal = {Commun. Contemp. Math.},
	volume  = {16},
	number  = {2},
	year    = {2014},
	pages   = {Paper No. 1350032}
}

@article{Feu,
	author  = {Feulefack, Pierre Aim{\'e}},
	title   = {The logarithmic {S}chr{\"o}dinger operator and associated {D}irichlet problems},
	journal = {J. Math. Anal. Appl.},
	volume  = {517},
	year    = {2023},
	pages   = {Paper No. 126656}
}

@article{FBS,
	author  = {Fern{\'a}ndez Bonder, Juli{\'a}n and Silva, Anal{\'\i}a},
	title   = {The concentration-compactness principle for {O}rlicz spaces and applications},
	journal = {Math. Nachr.},
	volume  = {297},
	number  = {11},
	year    = {2024},
	pages   = {4044--4066},
	doi     = {10.1002/mana.202300469}
}

@article{FJW,
	author  = {Feulefack, Pierre Aim{\'e} and Jarohs, Sven and Weth, Tobias},
	title   = {Small order asymptotics of the {D}irichlet eigenvalue problem for the fractional {L}aplacian},
	journal = {J. Fourier Anal. Appl.},
	volume  = {28},
	number  = {2},
	year    = {2022},
	pages   = {Paper No. 18},
	doi     = {10.1007/s00041-022-09908-8}
}

@misc{GS,
	author        = {Gallo, Marco and Schino, Jacopo},
	title         = {A {P}oho{\v{z}}aev minimization for normalized solutions: fractional sublinear equations of logarithmic type},
	year          = {2025},
	eprint        = {2503.24080},
	archivePrefix = {arXiv},
	primaryClass  = {math.AP},
	note          = {arXiv:2503.24080v2}
}

@article{HLW,
	author  = {Harrach, Bastian and Lin, Yi-Hsuan and Weth, Tobias},
	title   = {The {C}alder{\'o}n problem for the logarithmic {S}chr{\"o}dinger equation},
	journal = {J. Differential Equations},
	volume  = {444},
	year    = {2025},
	pages   = {Paper No. 113665}
}

@article{HSS,
	author  = {Hern{\'a}ndez-Santamar{\'\i}a, V{\'\i}ctor and Salda{\~n}a, Alberto},
	title   = {Small order asymptotics for nonlinear fractional problems},
	journal = {Calc. Var. Partial Differential Equations},
	volume  = {61},
	number  = {3},
	year    = {2022},
	pages   = {Paper No. 92}
}

@article{JW,
	author  = {Jarohs, Sven and Weth, Tobias},
	title   = {Local compactness and nonvanishing for weakly singular nonlocal quadratic forms},
	journal = {Nonlinear Anal.},
	volume  = {193},
	year    = {2020},
	pages   = {Paper No. 111431}
}

@article{Jean,
	author  = {Jeanjean, Louis},
	title   = {Existence of solutions with prescribed norm for semilinear elliptic equations},
	journal = {Nonlinear Anal.},
	volume  = {28},
	number  = {10},
	year    = {1997},
	pages   = {1633--1659},
	doi     = {10.1016/S0362-546X(96)00021-1}
}

@article{Las,
	author  = {Laskin, Nick},
	title   = {Fractional {S}chr{\"o}dinger equation},
	journal = {Phys. Rev. E},
	volume  = {66},
	number  = {5},
	year    = {2002},
	pages   = {056108},
	doi     = {10.1103/PhysRevE.66.056108}
}

@article{LW,
	author  = {Laptev, Ari and Weth, Tobias},
	title   = {Spectral properties of the logarithmic {L}aplacian},
	journal = {Anal. Math. Phys.},
	volume  = {11},
	number  = {3},
	year    = {2021},
	pages   = {Paper No. 133}
}

@book{Rab,
	author    = {Rabinowitz, Paul H.},
	title     = {Minimax Methods in Critical Point Theory with Applications to Differential Equations},
	series    = {CBMS Regional Conference Series in Mathematics},
	volume    = {65},
	publisher = {Amer. Math. Soc.},
	address   = {Providence, RI},
	year      = {1986}
}

@article{Szu,
	author  = {Szulkin, Andrzej},
	title   = {Ljusternik--{S}chnirelmann theory on {$C^1$}-manifolds},
	journal = {Ann. Inst. H. Poincar{\'e} Anal. Non Lin{\'e}aire},
	volume  = {5},
	number  = {2},
	year    = {1988},
	pages   = {119--139},
	doi     = {10.1016/S0294-1449(16)30348-1}
}

@book{Wil,
	author    = {Willem, Michel},
	title     = {Minimax Theorems},
	series    = {Progress in Nonlinear Differential Equations and their Applications},
	volume    = {24},
	publisher = {Birkh{\"a}user},
	address   = {Boston, MA},
	year      = {1996}
}

@misc{CZ,
	author        = {Chen, Huyuan and Zhou, Feng},
	title         = {On positive solutions of critical semilinear equations involving the logarithmic {L}aplacian},
	year          = {2024},
	eprint        = {2409.04797},
	archivePrefix = {arXiv},
	primaryClass  = {math.AP},
	note          = {arXiv:2409.04797v6}
}

@article{SS,
	author  = {Squassina, Marco and Szulkin, Andrzej},
	title   = {Multiple solutions to logarithmic {S}chr{\"o}dinger equations with periodic potential},
	journal = {Calc. Var. Partial Differential Equations},
	volume  = {54},
	year    = {2015},
	pages   = {585--597},
	doi     = {10.1007/s00526-014-0796-8}
}

@article{ZZ,
	author  = {Zhang, Qian and Zou, Wenming},
	title   = {Existence and asymptotics of normalized solutions for the logarithmic {S}chr{\"o}dinger system},
	journal = {Sci. China Math.},
	volume  = {67},
	number  = {9},
	year    = {2024},
	pages   = {2019--2048},
	doi     = {10.1007/s11425-022-2172-x}
}

@book{LL,
	author    = {Lieb, Elliott H. and Loss, Michael},
	title     = {Analysis},
	edition   = {Second},
	series    = {Graduate Studies in Mathematics},
	volume    = {14},
	publisher = {Amer. Math. Soc.},
	address   = {Providence, RI},
	year      = {2001}
}

@book{Struwe,
	author    = {Struwe, Michael},
	title     = {Variational Methods. Applications to Nonlinear Partial Differential Equations and Hamiltonian Systems},
	edition   = {Fourth},
	series    = {Ergebnisse der Mathematik und ihrer Grenzgebiete. 3. Folge},
	volume    = {34},
	publisher = {Springer-Verlag},
	address   = {Berlin},
	year      = {2008}
}

@article{BN,
	author  = {Brezis, Ha{\"\i}m and Nirenberg, Louis},
	title   = {Positive solutions of nonlinear elliptic equations involving critical {S}obolev exponents},
	journal = {Comm. Pure Appl. Math.},
	volume  = {36},
	number  = {4},
	year    = {1983},
	pages   = {437--477}
}

@article{Lieb,
	author  = {Lieb, Elliott H.},
	title   = {Sharp constants in the {H}ardy--{L}ittlewood--{S}obolev and related inequalities},
	journal = {Ann. of Math. (2)},
	volume  = {118},
	number  = {2},
	year    = {1983},
	pages   = {349--374}
}

@article{CT,
	author  = {Cotsiolis, Athanase and Tavoularis, Nikolaos K.},
	title   = {Best constants for {S}obolev inequalities for higher order fractional derivatives},
	journal = {J. Math. Anal. Appl.},
	volume  = {295},
	number  = {1},
	year    = {2004},
	pages   = {225--236}
}

@misc{HLZ,
	author        = {Hajaiej, Hichem and Li, Qinyang and Zhan, Weicheng},
	title         = {Strict rearrangement inequalities for logarithmic $p$-{L}aplacians},
	year          = {2026},
	eprint        = {2611.01366},
	archivePrefix = {arXiv},
	primaryClass  = {math.AP},
	note          = {arXiv:2611.01366v1}
}

@misc{AHP,
	author        = {Arora, Rakesh and Hajaiej, Hichem and Perera, Kanishka},
	title         = {Nonlocal {D}irichlet problems involving the logarithmic $p$-{L}aplacian},
	year          = {2025},
	eprint        = {2512.21959},
	archivePrefix = {arXiv},
	primaryClass  = {math.AP},
	note          = {arXiv:2512.21959v1}
}

@article{AS,
	author  = {Angeles, F. and Salda{\~n}a, Alberto},
	title   = {Small order limit of fractional {D}irichlet sublinear-type problems},
	journal = {Fract. Calc. Appl. Anal.},
	volume  = {26},
	number  = {4},
	year    = {2023},
	pages   = {1594--1631}
}

@article{DJS,
	author  = {Dyda, B. and Jarohs, Sven and Sk, F.},
	title   = {The {D}irichlet problem for the logarithmic $p$-{L}aplacian},
	journal = {Trans. Amer. Math. Soc.},
	volume  = {379},
	number  = {4},
	year    = {2026},
	pages   = {2717--2779}
}

@article{AGHV,
	author  = {Arora, Rakesh and Giacomoni, Jacques and Hajaiej, Hichem and Vaishnavi, Arshi},
	title   = {Sharp embeddings and existence results for logarithmic $p$-{L}aplacian equations with critical growth},
	journal = {NoDEA Nonlinear Differential Equations Appl.},
	volume  = {33},
	year    = {2026},
	pages   = {Paper No. 84}
}

@article{AL,
	author  = {Almgren, Jr., Frederick J. and Lieb, Elliott H.},
	title   = {Symmetric decreasing rearrangement is sometimes continuous},
	journal = {J. Amer. Math. Soc.},
	volume  = {2},
	number  = {4},
	year    = {1989},
	pages   = {683--773}
}

\end{document}